\documentclass[12pt]{amsart}
\usepackage[scale=0.65, centering, headheight=14pt]{geometry}
\usepackage[latin1]{inputenc}
\usepackage[T1]{fontenc}
\usepackage{lmodern}
\usepackage{times}
\usepackage[english]{babel}
\usepackage{esint}
\usepackage{mathtools}

\usepackage{xcolor,amsmath,mathrsfs,amssymb,accents,graphicx,epstopdf, amsthm}
\usepackage{ bbold }
\usepackage{comment}
\usepackage{float}
\usepackage{subfig}
\usepackage{tikz}

\usepackage{textgreek}

\usepackage{bbm}
\usepackage{xfrac}
\usepackage{array} 
\usepackage{aliascnt}
\usepackage{booktabs} 

\usepackage{verbatim} 

\usepackage{dsfont}
\usepackage{enumerate}
\usepackage{centernot}
\usepackage{tikz-cd}

\usepackage{microtype}
\usepackage{paralist} 
\usepackage{cases}
\usepackage[alphabetic,nobysame]{amsrefs}
\allowdisplaybreaks

\usepackage{braket}
\usepackage{bm}

\usepackage[citecolor=blue,colorlinks]{hyperref}
\addto\extrasenglish{}

\numberwithin{equation}{section}

\newtheorem{theorem}{Theorem}[section]

\newtheorem{lemma}[theorem]{Lemma}
\newtheorem{definition}[theorem]{Definition}
\newtheorem{remark}[theorem]{Remark}
\newtheorem{proposition}[theorem]{Proposition}
\newtheorem{corollary}[theorem]{Corollary}

\usepackage{enumitem,xparse}
\newlist{Claim}{description}{2}
\setlist[Claim]{labelindent=2em,leftmargin=*}
\newif\ifInsideClaim
\newcounter{claim}[theorem]
\newcounter{cclaim}[claim]

\let\originalqedsymbol\qedsymbol

\newcommand{\N}{\mathbb{N}}
\newcommand{\R}{\mathbb{R}}

\newcommand{\Leb}[1]{{\mathscr L}^{#1}} 

\newcommand{\x}{\times}

\renewcommand{\a}{\alpha}
\renewcommand{\b}{\beta}

\newcommand{\e}{\varepsilon}
\newcommand{\g}{\gamma}
\newcommand{\G}{\Gamma}
\renewcommand{\l}{\lambda}

\newcommand{\n}{\nabla}

\newcommand{\s}{\sigma}

\renewcommand{\t}{\tau}

\renewcommand{\i}{\infty}

\renewcommand\div{\operatorname{div}}

\newcommand{\supp}{\operatorname{supp}}

\newcommand{\vo}{\vec{o}\@ifnextchar{^}{\,}{}}

 \newcommand{\bb}{{\mbox{\boldmath$b$}}}

 \newcommand{\uu}{{\mbox{\boldmath$u$}}}
 \newcommand{\vv}{{\mbox{\boldmath$v$}}}

 \newcommand{\tauV}{{\kern-3pt\tau}}

 \newcommand{\XX}{{\mbox{\boldmath$X$}}}

 \newcommand{\oVVVk}{\overline{\mbox{\boldmath$V$}}\kern-3pt}
 \newcommand{\tVVVk}{\tilde{\mbox{\boldmath$V$}}\kern-3pt}

 \newcommand{\aalpha}{{\mbox{\boldmath$\alpha$}}}
 \newcommand{\bbeta}{{\mbox{\boldmath$\beta$}}}
 \newcommand{\ddelta}{{\mbox{\boldmath$\delta$}}}

 \newcommand{\mmu}{{\mbox{\boldmath$\mu$}}}
 \newcommand{\nnu}{{\mbox{\boldmath$\nu$}}}

 \newcommand{\ssigma}{{\mbox{\boldmath$\sigma$}}}
 
 \newcommand{\ppi}{{\mbox{\boldmath$\pi$}}}

 \newcommand{\eeta}{{\mbox{\boldmath$\eta$}}}
\newcommand{\bmu}{{\mbox{\boldmath$\mu$}}}
\newcommand{\kkappa}{{\mbox{\boldmath$\kappa$}}}

	\title[Unique Markovian selection of integral curves]{On the unique Markovian selection\\ of integral curves of a vector field singular\\ over a countable set of times}
\author [J. Pitcho]{Jules Pitcho$^{*}$}
\thanks{$^{*}$Corresponding author.}
\address{Jules Pitcho
	\hfill\break
GSSI, Via Michele Iacobucci, 2, 67100, L'Aquila, Italy}
\email{jules.pitcho@gssi.it}

\makeatletter\newcommand{\customlabel}[2]{\protected@edef\@currentlabel{#2}\phantomsection\label{#1}}\makeatother
\begin{document}
\begin{abstract}
	Let $D\subset\R$ be a closed countable set, and let $\bb$ be a divergence-free vector field which satisfies a growth hypothesis at infinity. Assume that $\bb\in L^1_{loc}(\R\backslash D;BV_{loc}(\R^d;\R^d))$. We prove that there exists a unique incompressible measure concentrated on integral curves of $\bb$ which satisfies the Markov property. As a consequence, we obtain a new selection principle for the associated continuity equation. Let $\beta:\R\to[0,+\infty)$ be strictly convex with $\beta(0)=0$. For every bounded initial datum $\bar\rho$ with $\int\beta(\bar\rho)\,dx<+\infty$, the continuity equation admits a unique bounded solution whose total entropy $\int\beta(\rho_t)\,dx$ is non-increasing in time. This solution does not depend on $\beta$, and it is transported by the Markovian measure. In particular, monotonicity of a single entropy, such as the square of the $L^2$ norm, selects a unique solution. We also provide an example of a vector field in $L^1_{loc}(\R\backslash \{0\};BV_{loc}(\R^2;\R^2))$ admitting an incompressible measure on its integral curves that is not Markovian.
\end{abstract}
	\maketitle
\tableofcontents
\section{Introduction}

\subsection{Motivation} A classical endeavour in the study of differential equations consists in establishing uniqueness of solutions in a well-chosen class. When no uniqueness class can be identified, a reasonable objective is to establish some form of uniqueness for measures concentrated on the solutions of the differential equation under consideration. For instance, for divergence-free vector fields whose spatial bounded variation norm is time integrable, the work of Ambrosio \cite{Ambrosio04} identifies a unique measure on solutions of the corresponding ODE satisfying a condition of incompressibility, in spite of the failure of uniqueness of solutions of the ODE \cite{Pitcho_Sorella23}. This measure is in fact induced by a Borel measurable flow map.

For divergence-free vector fields whose spatial bounded variation norm is not time integrable at the initial time, it was proved in \cite{Pitcho26a} that one can also identify a unique measure on solutions of the ODE satisfying a condition of incompressibility. It was further shown there that this measure \emph{need not} be induced by a flow map, i.e.\ the flow can be genuinely stochastic.

The aim of this paper is to propose the Markov property as a candidate to restore uniqueness amongst incompressible measures concentrated on solutions of the ODE. We do so for vector fields whose spatial bounded variation norm fails to be time integrable only over a closed countable set of times. We also propose a corresponding selection criterion for the associated continuity equation. 

\subsection{Why incompressibility is in general not enough}
Consider a vector field whose spatial bounded variation norm is time integrable away from a single singular time. By the result of \cite{Pitcho26a} recalled above, incompressibility determines a unique measure on the integral curves defined before the singular time, and a unique measure on the integral curves defined after it (see Theorem \ref{thm_unique_lagrang_rep}).

However, these two measures do not determine an incompressible measure on integral curves defined across the singular time. Indeed, such a measure must also specify how the trajectories arriving at a given point at the singular time are continued by the trajectories leaving this point. Any choice of this coupling, which may even depend on the past of the trajectory, produces an incompressible measure concentrated on integral curves of the vector field. This freedom is genuine: we construct a vector field which is singular at a single time, and which admits at least two distinct incompressible measures concentrated on its integral curves (Theorems \ref{thm_main} and \ref{thm_two_non_markov}).

The Markov property removes exactly this freedom. A measure on paths satisfies the Markov property if, at every time, the past and the future of a trajectory are conditionally independent given its present position (Definition \ref{def_markov}). At a singular time, this forces the trajectories arriving at a point and the trajectories leaving it to be coupled independently, and hence determines the measure.

\subsection{Main results}
We refer to Section \ref{sec_prelim} for the precise definitions of divergence-free vector fields, of Lagrangian representations (Definition \ref{def_lagrangian}), of the growth hypothesis \eqref{eqn_GH}, which is the classical growth condition of DiPerna--Lions and Ambrosio, and of the Markov property (Definition \ref{def_markov}). Our main result is the following.
\begin{theorem}\label{thm_main}
		Consider a divergence-free Borel vector field $\bb:\R\times \R^d\to \R^d$, and a closed countable subset $D$ of $\R$. Assume that $\bb$ satisfies \eqref{eqn_GH} on $\R$, and that $$\bb\in L^1_{loc}(\R\backslash D;BV_{loc}(\R^d;\R^d)).$$
		Then there exists a unique Lagrangian representation of $(1,\bb)$ which satisfies the Markov property.
	\end{theorem}
The following theorem shows that, within the framework of Theorem \ref{thm_main}, the Markov property cannot be dropped: without it, uniqueness fails already for a single singular time.
	\begin{theorem}\label{thm_two_non_markov}
		There exists a bounded, divergence-free Borel vector field $\bb:\R\times \R^2\to\R^2$, which satisfies \eqref{eqn_GH} on $\R$ and lies in $$L_{loc}^1(\R\backslash \{0\};BV_{loc}(\R^2;\R^2)),$$ for which some Lagrangian representation of $(1,\bb)$ is not Markovian.
	\end{theorem}
The vector field in the above theorem was originally constructed in \cite{DeLellis_Giri22}, building on \cite{Depauw03}.

We then turn to the continuity equation $\partial_t\rho+\div(\rho\,\bb)=0$. For a vector field as in Theorem \ref{thm_main}, bounded weak solutions with a given initial datum are in general not unique, since a solution may, right after a singular time, recover oscillations which it lost at that time. We show that this is the only obstruction: the Markovian measure of Theorem \ref{thm_main} selects, for every strictly convex entropy $\beta$ and every bounded initial datum with finite $\beta$-entropy, the unique solution of the continuity equation whose total $\beta$-entropy is non-increasing in time. We refer to Definition \ref{def_weak_sol} in Section \ref{sec_def_rem} for the notions of weak solution, entropy and $\beta$-monotone solution.

\begin{theorem}\label{thm_PDE}
	Let $\bb$ and $D$ be as in Theorem \ref{thm_main}, let $\eeta$ be the unique Lagrangian representation of $(1,\bb)$ satisfying the Markov property, let $\beta$ be a strictly convex entropy, and let $s\in\R$. For every $\bar\rho\in L^\infty(\R^d)$ with $\int_{\R^d}\beta(\bar\rho(x))dx<+\infty$, there exists a unique $\beta$-monotone solution $\rho$ on $[s,+\infty)$ with initial datum $\bar\rho$, in the sense of Definition \ref{def_weak_sol}, and it is given for every $t\in[s,+\infty)$ by
		\begin{equation*}
		\int_{\R^d}\phi(y)\rho_t(y)dy=\int_\G\phi(\g(t))\bar\rho(\g(s))\eeta(d\g)\qquad\text{for every }\phi\in L^1(\R^d).
		\end{equation*}
In particular, $\rho$ does not depend on the choice of the strictly convex entropy $\beta$, and it is $\tilde\beta$-monotone for every entropy $\tilde\beta$ with $\int_{\R^d}\tilde\beta(\bar\rho(x))dx<+\infty$.
\end{theorem}
\subsection{Definitions and remarks}\label{sec_def_rem}
We now define the notions of solutions used in Theorem \ref{thm_PDE}, and comment on the main results.
\begin{definition}\label{def_weak_sol}
	We use the notation of Section \ref{sec_notation}.
	Let $I=[a,c]$ be a closed interval with $a\in\R$ and $c\in(a,+\infty]$, let $\bb:I\times\R^d\to\R^d$ be a Borel vector field with $\bb\in L^1_{loc}(I\times\R^d;\R^d)$, and let $\bar\rho\in L^\infty(\R^d)$. A map $\rho\in L^\infty(I\times \R^d)$ is said to be a weak solution on $I$ with initial datum $\bar\rho$ if the following hold:
	\begin{enumerate}
		\item the map $I\ni t\longmapsto \rho_t\in L^\infty(\R^d)$ is continuous for the weak-star topology on $L^\infty(\R^d)$,
		\item the trace of $\rho$ at time $a$ is $\bar\rho$, i.e.\ $\rho_a=\bar\rho,$
		\item  we have that
		\begin{equation}\label{eqn_PDE}
		\div_{t,x}\big(\rho(1,\bb)\big)=0 \text{ in the sense of distributions on $\mathring I\times\R^d$}.
		\end{equation}
	\end{enumerate}
An \textit{entropy} is a convex function $\beta:\R\to[0,+\infty)$ with $\beta(0)=0$. Given an entropy $\beta$, we say that a weak solution $\rho$ on $I$ is \textit{$\beta$-monotone} if $\int_{\R^d}\beta(\rho_t(x))dx<+\infty$ for every $t\in I$, and the map $$I\ni t\longmapsto \int_{\R^d}\beta(\rho_t(x))\,dx\in[0,+\infty)$$ is non-increasing. For $\beta(r)=r^2$, this means that the $L^2$ norm of $\rho_t$ is non-increasing in time. Other examples of strictly convex entropies are $\beta(r)=|r|^p$ with $p\in(1,+\infty)$.
\end{definition}

\medskip
Note that the restriction of a $\beta$-monotone solution on $I$ to a closed subinterval $[a',c']\subset I$ is a $\beta$-monotone solution on $[a',c']$ with initial datum $\rho_{a'}$. When $\bb$ is divergence-free, a regularisation and compactness argument proves existence of weak solutions for every initial datum in $L^\infty(\R^d)$, see also Lemma \ref{lem_ineq}. Uniqueness may fail, and Theorem \ref{thm_PDE} shows that it is restored amongst $\beta$-monotone solutions, for any strictly convex entropy $\beta$.

\begin{remark}
The set $D$ in Theorem \ref{thm_main} need not be discrete: for instance, $D=\{0\}\cup\{1/(n+1)\,:\,n\in\N\}$ is allowed, although $0$ has no successor in $D$. Moreover, given a Borel vector field $\bb:\R\times\R^d\to\R^d$, consider the set
$$D_\bb:=\big\{t\in\R\;:\;\bb\notin L^1((t-\delta,t+\delta);BV_{loc}(\R^d;\R^d))\text{ for every }\delta>0\big\}.$$
This set is closed, and $\bb\in L^1_{loc}(\R\backslash D_\bb;BV_{loc}(\R^d;\R^d))$ by compactness. Furthermore, $D_\bb\subset D$ for every closed set $D\subset\R$ such that $\bb\in L^1_{loc}(\R\backslash D;BV_{loc}(\R^d;\R^d))$. Hence the hypothesis on $D$ in Theorem \ref{thm_main} amounts to the countability of $D_\bb$. When $D$ is finite, the proof may proceed by induction over consecutive elements of $D$. In general, it relies on the induction principle of Lemma \ref{lem_induction}, for which countability of $D$ is precisely what is required, see Remark \ref{rem_induction_sharp}. We do not know whether Theorem \ref{thm_main} holds when $D$ contains a non-empty perfect set, such as a Cantor set.
\end{remark}

\begin{remark}[A measure rather than a flow]
The Lagrangian representation given by Theorem \ref{thm_main} need not be induced by a flow map. Away from singular times, it is: if $J$ is a closed interval whose interior does not meet $D$, then at every time in the interior of $J$, the disintegration of its restriction to $J$ consists of Dirac masses, by Theorem \ref{thm_unique_lagrang_rep}. At a singular time, however, the trajectories passing through a given point may genuinely split. This already happens for Depauw's vector field, which is singular only at the initial time: the unique Lagrangian representation of $(1,\bb)$ is then genuinely stochastic \cite{Pitcho26a}. Thus Theorem \ref{thm_main} selects a measure on integral curves, and not a flow.
\end{remark}

Theorem \ref{thm_PDE} shows that the Markov property on the Lagrangian side corresponds to an entropy admissibility condition on the Eulerian side, in the spirit of Kru\v{z}kov's theory.
\begin{remark}[Analogy with entropy solutions]
Theorem \ref{thm_PDE} may be compared with Kru\v{z}kov's theory of entropy solutions of scalar conservation laws \cite{Kruzkov70}. There, weak solutions with a given initial datum are not unique. Uniqueness is restored by requiring the entropy inequalities $\partial_t\beta(u)+\div q_\beta(u)\leq0$ for every convex entropy $\beta$ with flux $q_\beta$. Thus entropy is conserved where the solution is smooth, and it may only be dissipated, never created, at shocks.

\medskip
In the present setting, the non-uniqueness stems from the roughness of the vector field rather than from a nonlinearity, but the structure is similar. For an entropy $\beta$, the total entropy $\int_{\R^d}\beta(\rho_t(x))dx$ of a weak solution is conserved on every interval free of singular times, by Lemma \ref{lem_interval_unique}. Moreover, $\beta$-monotonicity requires that it may only be dissipated, never created, at singular times. For the selected solution, every entropy indeed only decreases through jumps at points of $D$, see Corollary \ref{cor_pure_jump}.

\medskip
Proposition \ref{prop_contraction} provides the counterpart of Kru\v{z}kov's $L^1$ contraction. Any two $\beta$-monotone solutions $\rho,\rho'$ on $[s,+\infty)$ satisfy
\begin{equation*}
\int_{\R^d}\psi(\rho_t(x)-\rho'_t(x))\,dx\leq\int_{\R^d}\psi(\rho_s(x)-\rho'_s(x))\,dx\qquad\text{for every }t\in[s,+\infty),
\end{equation*}
for every entropy $\psi$ such that $\psi(r_1-r_2)\leq C(\beta(r_1)+\beta(r_2))$ for all $r_1,r_2\in\R$ and some $C\in[0,+\infty)$. For $\beta(r)=|r|^p$ with $p\in(1,+\infty)$, we may take $\psi=\beta$, which gives
\begin{equation*}
\|\rho_t-\rho'_t\|_{L^p(\R^d)}\leq\|\rho_s-\rho'_s\|_{L^p(\R^d)}\qquad\text{for every }t\in[s,+\infty).
\end{equation*}

\medskip
Four differences with Kru\v{z}kov's theory should be noted.
\begin{enumerate}
\item \emph{A single entropy.} Kru\v{z}kov's condition involves all convex entropies, in local form. For one-dimensional scalar conservation laws with uniformly convex flux, a single uniformly convex entropy is known to suffice \cite{Panov94,DeLellis_Otto_Westdickenberg04}. Here, thanks to the linearity of the equation, a single strictly convex entropy, in integrated form, selects the solution in any dimension. Moreover, all strictly convex entropies select the same solution, which is then $\tilde\beta$-monotone for every entropy $\tilde\beta$ with finite initial value.
\item \emph{Strict convexity.} Strict convexity cannot be dispensed with: for the entropy $\beta(r)=|r|$, monotonicity does not select a unique solution, see Proposition \ref{prop_abs_value}.
\item \emph{A Lagrangian counterpart.} The admissibility condition has an exact Lagrangian counterpart, namely the Markov property of the measure transporting the solution.
\item \emph{Vanishing viscosity.} Kru\v{z}kov's entropy solution is also the limit of vanishing viscosity. Other approximation procedures, such as Brenier's transport-collapse scheme \cite{Brenier83} or approximations by degenerate diffusion \cite{Marcati89}, also lead to it. For strictly hyperbolic systems in one space dimension with initial data of small total variation, Bianchini and Bressan showed that vanishing viscosity limits are the unique entropy weak solutions \cite{Bianchini_Bressan05}. By contrast, here the selected solution need not be the limit of vanishing diffusivity. Indeed, the vector field of \cite{CCS23} is H\"older continuous and smooth away from a single time, so that it satisfies the assumptions of Theorem \ref{thm_main}, with $D$ consisting of this single time. Yet, for a smooth initial datum, vanishing diffusivity admits a limit point whose $L^2$ norm on the torus vanishes at the singular time and is then recovered, in violation of the monotonicity of the $L^2$ norm.
\end{enumerate}
\end{remark}

\begin{remark}[An evolution]
The solutions given by Theorem \ref{thm_PDE} for different initial times are consistent. For $s\leq t$, let $P_{t,s}$ be the map which sends $\bar\rho\in L^\infty(\R^d)$ to the value at time $t$ of the solution with initial datum $\bar\rho$ at time $s$, given by the formula of Theorem \ref{thm_PDE}. Then we have $P_{u,s}=P_{u,t}\circ P_{t,s}$ for all $s\leq t\leq u$, by \eqref{eqn_propagation}. Each map $P_{t,s}$ is linear and is given by a bistochastic kernel, namely the law of the position at time $s$ of a curve distributed according to $\eeta$, conditionally on its position at time $t$. In particular, $P_{t,s}$ preserves non-negativity and constants, and it does not increase $\int\tilde\beta(\bar\rho)\,dx$ for any entropy $\tilde\beta$. The maps $P_{t,s}$ are thus defined on all of $L^\infty(\R^d)$, and form an evolution there. Theorem \ref{thm_PDE} characterises $P_{t,s}\bar\rho$ as the unique $\beta$-monotone solution whenever $\int\beta(\bar\rho)\,dx<+\infty$ for some strictly convex entropy $\beta$, for instance on $L^2\cap L^\infty(\R^d)$ with $\beta(r)=r^2$. Without such a condition, uniqueness of bounded weak solutions may fail. For instance, for the vector field of Section \ref{sec_example} with initial time $0$, the constant datum $1/2$ is transported to the constant $1/2$. However, it is also the initial datum of another bounded solution, which develops chessboard oscillations at every scale right after time $0$, and becomes a chessboard pattern at time $1$.
\end{remark}

\subsection{Strategy of the proofs}
\begin{figure}[ht]
\centering
\resizebox{\linewidth}{!}{%
\begin{tikzpicture}[
box/.style={draw, rounded corners, align=center, minimum width=5cm, font=\footnotesize, inner sep=4pt, fill=white},
main/.style={box, very thick},
side/.style={box, dashed},
arr/.style={->, >=stealth, thick},
sharp/.style={->, >=stealth, thick, dashed}]
\node[box] (amb) at (1.0,0) {Ambrosio's theorem\\(Theorem \ref{thm_ambrosio})};
\node[box] (sup) at (7.4,0) {Superposition principle\\(Theorem \ref{thm_superposition})};
\node[box] (free) at (4.2,-1.9) {Intervals free of singular\\times: a unique Lagrangian\\representation, which is\\Markovian (Theorem \ref{thm_unique_lagrang_rep})};
\node[box] (glue) at (1.0,-3.9) {Gluing on adjacent intervals\\by the product coupling\\(Lemma \ref{lem_markov_unique})};
\node[box] (lim) at (7.4,-3.9) {Passage to the limit at\\accumulation points of\\singular times (Lemma \ref{lem_limit})};
\node[box] (ind) at (4.2,-6.5) {Induction over closed\\countable sets (Lemma \ref{lem_induction})};
\node[main] (T1) at (4.2,-8.3) {\textbf{Theorem \ref{thm_main}}:\\unique Markovian Lagrangian\\representation};
\node[box] (mono) at (4.2,-10.2) {Solutions transported by a\\Markovian measure are\\$\beta$-monotone (Lemma \ref{lem_monotone})};
\node[box] (flow) at (13.4,-1.9) {Away from singular times,\\weak solutions are transported\\by measure-preserving maps\\(Lemma \ref{lem_interval_unique})};
\node[box] (rc) at (13.4,-3.9) {Strict convexity forbids\\the creation of oscillations\\(Lemma \ref{lem_right_continuity})};
\node[box] (contr) at (13.4,-6.5) {Contraction for $\beta$-monotone\\solutions (Proposition \ref{prop_contraction})};
\node[main] (T3) at (13.4,-10.2) {\textbf{Theorem \ref{thm_PDE}}:\\unique $\beta$-monotone solution,\\transported by the\\Markovian measure};
\node[side] (T2) at (4.2,-12.3) {\textbf{Theorem \ref{thm_two_non_markov}}: a\\non-Markovian Lagrangian\\representation (Section \ref{sec_example})};
\node[side] (P) at (13.4,-12.3) {Strict convexity cannot\\be dropped (Proposition \ref{prop_abs_value})};
\draw[arr] (amb) -- (free);
\draw[arr] (sup) -- node[right, font=\scriptsize, pos=0.65] {existence} (free);
\draw[arr] (free) -- node[right, font=\scriptsize, pos=0.72] {(F1)} (ind);
\draw[arr] (glue) -- node[left, font=\scriptsize, pos=0.55] {(F2)} (ind);
\draw[arr] (lim) -- node[right, font=\scriptsize, pos=0.55] {(F3)} (ind);
\draw[arr] (ind) -- (T1);
\draw[arr] (T1) -- (mono);
\draw[arr] (free) -- (flow);
\draw[arr, rounded corners=6pt] (flow.east) -- ++(0.7,0) |- (contr.east);
\draw[arr] (rc) -- (contr);
\draw[arr] (ind) -- (contr);
\draw[arr] (contr) -- node[right, font=\scriptsize] {uniqueness} (T3);
\draw[arr] (mono) -- node[above, font=\scriptsize] {existence} (T3);
\draw[sharp] (T2.west) to[out=150,in=210] node[left, font=\scriptsize, align=center] {Markov property\\needed} (T1.west);
\draw[sharp] (P) -- (T3);
\end{tikzpicture}}
\caption{Articulation of the main results. Solid arrows indicate logical dependence. Dashed boxes and arrows indicate examples showing that the assumptions cannot be dropped.}\label{fig_strategy}
\end{figure}
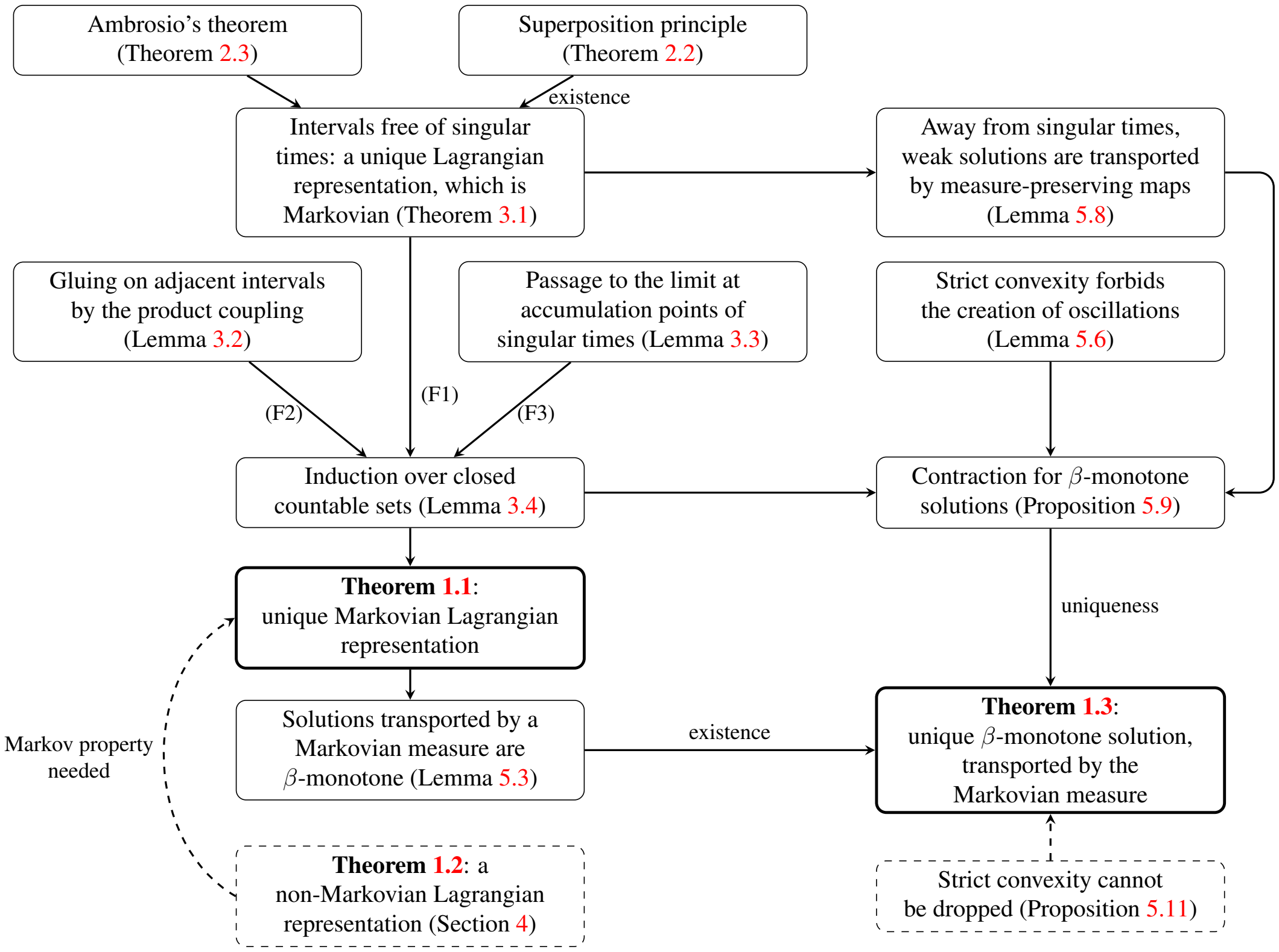

Figure \ref{fig_strategy} summarises how the results of this paper fit together.

The proof of Theorem \ref{thm_main} proceeds as follows. First, on each closed interval whose interior contains no singular time, we show that the incompressible measure concentrated on integral curves is unique, by combining Ambrosio's theorem on compact subintervals of the interior with the fact that cylinder sets involving only interior times generate the Borel $\s$-algebra. Moreover, at every interior time, this measure is supported on a single trajectory through almost every point, and is therefore Markovian (Theorem \ref{thm_unique_lagrang_rep}). Second, we show that two Markovian measures defined on adjacent intervals can be glued in a unique way into a Markovian measure on their union, namely by the product coupling at the common endpoint (Lemma \ref{lem_markov_unique}). When $D$ is finite, uniqueness then follows by induction over consecutive singular times. In general, singular times may accumulate, and we replace this induction by an induction principle over closed countable sets (Lemma \ref{lem_induction}). Consider a property of intervals which holds on intervals free of singular times, which is stable under gluing adjacent intervals, and which passes from all compact subintervals of an open interval to its closure. Then this property holds on every closed interval with non-empty interior. Indeed, the set of times near which such a property fails is closed, contained in $D$, and has no isolated point, so that it is empty by countability of $D$. Existence at accumulation points of singular times follows from a compactness argument on the space of continuous paths, the growth hypothesis preventing integral curves from escaping to infinity at such points (Lemma \ref{lem_limit}).

For Theorem \ref{thm_two_non_markov}, we use the vector field of De Lellis and Giri \cite{DeLellis_Giri22}, consisting of Depauw's construction on the time interval $[-1,0]$, reflected in time on $[0,1]$. The resulting vector field transports a chessboard pattern at time $-1$ to the uniform density $1/2$ at time $0$, and back to the same chessboard at time $1$. Consider the incompressible measure which keeps track of colours, i.e.\ which glues trajectories coming from white squares at time $-1$ only to trajectories going to white squares at time $1$, and likewise for black squares. This measure is not Markovian. Indeed, the Markov property forgets the colour at time $0$, where the density is uniform, and therefore also glues white to black.

For Theorem \ref{thm_PDE}, the Markov property implies that the solution at a later time is obtained from the solution at an earlier time through a bistochastic kernel, which yields monotonicity of every entropy by Jensen's inequality. For uniqueness, we use that, on every interval free of singular times, the measure is induced by measure-preserving maps, so that any integral distance $\int\psi(\rho_t-\rho'_t)\,dx$ between two solutions is constant there. Monotonicity of a strictly convex entropy forbids oscillations from appearing right after any given time, which makes such a distance right-continuous in time for a suitable convex $\psi$ adapted to $\beta$. Since it is also lower semicontinuous, the induction principle above shows that it is non-increasing. Hence it vanishes identically when the two solutions have the same initial datum, since it vanishes at the initial time.

\subsection{Review of relevant literature}

\emph{Well-posedness.} For divergence-free vector fields whose spatial Sobolev, respectively bounded variation, norm is integrable in time, the theory of DiPerna and Lions \cite{DiPerna_Lions89}, respectively Ambrosio \cite{Ambrosio04}, yields uniqueness of bounded weak solutions of the transport equation and of the regular Lagrangian flow. By the superposition principle \cite{Ambrosio04,AGS08}, this implies uniqueness of the Lagrangian representation of $(1,\bb)$. We refer to \cite{AC14} for a survey, to \cite{Crippa_DeLellis08} for quantitative estimates, and to \cite{ABC14,Bianchini_Bonicatto20,Bianchini_DeNitti22,ABRV26,Galeati25} for further developments.

\emph{Failure of time integrability.} Following ideas of Aizenman \cite{Aizenman78}, Depauw \cite{Depauw03} constructed a bounded, divergence-free vector field in $L^1_{loc}((0,1];BV_{loc}(\R^2;\R^2))$ for which the transport equation admits a non-trivial bounded solution with zero initial datum. Related self-similar constructions appear in the study of mixing \cite{ACM19}. For vector fields singular only at the initial time, there is a unique incompressible measure on integral curves, which is genuinely stochastic for Depauw's vector field \cite{Pitcho26a,Pitcho26b}, notwithstanding that measure-preserving selections need not exist \cite{Pappalettera25}.

\emph{Non-uniqueness.} Without a restriction on the integrability of the density, uniqueness fails even for time-integrable Sobolev vector fields, as shown by Modena and Sz\'ekelyhidi \cite{Modena_Szekelyhidi18,Modena_Szekelyhidi19} by convex integration. See \cite{Modena_Sattig20,Sattig_Szekelyhidi23,Cheskidov_Luo21,Brue_Colombo_DeLellis21,Pitcho_Sorella23,Kumar24,Cianfrocca_Modena26} for sharper and related results, including non-uniqueness of integral curves.

\emph{Selection criteria.} Regularisation of the vector field is not a selection criterion in general. De Lellis and Giri \cite{DeLellis_Giri22} constructed a bounded, non-autonomous, divergence-free vector field on $\R^2$ for which different smooth approximations select different solutions, see also \cite{Ciampa_Crippa_Spirito20,Pitcho25}. Regularisation nevertheless selects a single solution for a class of vector fields containing Depauw's \cite{Pitcho24}. Noise restores well-posedness \cite{FGP10}, and the zero-noise limit, or vanishing diffusivity, has been studied for ordinary differential equations \cite{Bafico_Baldi82,Delarue_Flandoli14} and for the transport equation \cite{Attanasio_Flandoli09,Bonicatto_Ciampa_Crippa22,CLP25,GGS26}. For vector fields singular at the initial time, it selects the unique incompressible measure \cite{Pitcho26b}. Vanishing diffusivity is closely related to anomalous dissipation \cite{DEIJ22,Armstrong_Vicol25,Burczak_Szekelyhidi_Wu23} and to spontaneous stochasticity \cite{BGK98,E_VandenEijnden00}. For suitable H\"older continuous vector fields, neither vanishing diffusivity nor regularisation provides a selection criterion \cite{CCS23}. For the incompressible Euler equations, the energy inequality fails to restore uniqueness \cite{DeLellis_Szekelyhidi10}, and for the forced 2D Euler equations, the vanishing viscosity limit is unique or not depending on the size of the initial perturbation relative to the viscosity \cite{Albritton_Colombo_Mescolini25}. By contrast, Theorem \ref{thm_PDE} shows that, in our setting, monotonicity of a single strictly convex entropy, such as the square of the $L^2$ norm, selects a unique solution.

\emph{Measures on path space and Markov selection.} Probability measures on path space with incompressible marginals go back to the generalised flows of Brenier \cite{Brenier89}. Consistent families of Markov kernels appear as stochastic flows of kernels \cite{LeJan_Raimond02,LeJan_Raimond04}, see also \cite{Tsirelson04}. The selection of Markovian solutions goes back to Krylov \cite{Krylov73}, see also \cite{Stroock_Varadhan79}*{Chapter 12}, and was used for the stochastic Navier--Stokes equations \cite{Flandoli_Romito08}, for semiflows \cite{Cardona_Kapitanski20}, for discontinuous ordinary differential equations \cite{Bressan_Mazzola_Nguyen23}, and on path spaces \cite{Pitcho26c}. These results provide \emph{existence} of Markov selections, which are in general not unique. In the present setting, Theorem \ref{thm_main} shows that the Markov property singles out a \emph{unique} incompressible measure on integral curves, and Theorem \ref{thm_two_non_markov} shows that it cannot be dispensed with.

\subsection{Organisation of the paper}
Section \ref{sec_prelim} collects notation and preliminaries: disintegrations, Lagrangian representations, the superposition principle and Ambrosio's theorem, and the Markov property. Section \ref{sec_proof_main} is devoted to the proof of Theorem \ref{thm_main}. Section \ref{sec_example} contains the construction proving Theorem \ref{thm_two_non_markov}, and Section \ref{sec_PDE} the proof of Theorem \ref{thm_PDE}, together with the fact that strict convexity of the entropy cannot be dispensed with (Proposition \ref{prop_abs_value}).

\section{Preliminaries}\label{sec_prelim}
In this section, we fix our notation, and we recall the tools used throughout the paper: disintegrations, Lagrangian representations, the superposition principle, Ambrosio's theorem and the Markov property.
\subsection{Notation}\label{sec_notation}

\medskip
\emph{General notation.} We use the convention that the set of natural numbers contains $0$, that is, $\N=\{0,1,2,\dots\}$. Given a map $f$ defined on a set $X$ and a subset $Y\subset X$, we denote by $f\lfloor_Y$ the restriction of $f$ to $Y$. In particular, given an interval $I$ and a vector field $\bb:\R\times\R^d\to\R^d$, we denote by $\bb\lfloor_I:I\times \R^d\to\R^d$ the restriction of $\bb$ to $I\times\R^d$, and given a map $\rho$ defined on $I\times\R^d$ and a subinterval $J\subset I$, we denote by $\rho\lfloor_J$ its restriction to $J\times\R^d$. Given a set $A$, we denote by $\chi_A$ its indicator function.

\medskip
\emph{Measures.} Throughout the paper, $X$ and $Y$ denote Polish spaces, i.e.\ separable topological spaces whose topology is induced by a complete metric, and we endow them with their Borel $\s$-algebras. All measures are positive Borel measures, unless otherwise stated. We denote by $\Leb{d}$ the Lebesgue measure on $\R^d$, and by $\ddelta_x$ the Dirac mass at a point $x\in X$. Given a measure $\mu$ on $X$ and a Borel subset $A\subset X$, we denote by $\mu\lfloor_A$ the restriction of $\mu$ to $A$, defined by $\mu\lfloor_A(B):=\mu(A\cap B)$ for every Borel set $B\subset X$. Given a Borel map $f:X\to Y$, the push-forward of $\mu$ by $f$ is the measure on $Y$ defined by $f_\#\mu(B):=\mu(f^{-1}(B))$ for every Borel set $B\subset Y$. A Borel map $f:\R^d\to\R^d$ is said to be measure preserving if $f_\#\Leb{d}=\Leb{d}$. A sequence $(\mu_n)_{n\in\N}$ of finite measures on $X$ converges narrowly to a finite measure $\mu$ if $\int_X\phi\,d\mu_n\to\int_X\phi\,d\mu$ for every bounded continuous function $\phi:X\to\R$.

\medskip
\emph{Paths.} Given $a,c\in[-\infty,+\infty]$ with $a\leq c$, we write $[a,c]:=\{t\in\R\,:\,a\leq t\leq c\}$, and we call such sets closed intervals. We consider the space $\G:=C(\R;\R^d)$ of continuous paths from $\R$ into $\R^d$, which we endow with the topology of uniform convergence on compact sets. It is a Polish space. For every $t\in \R$, we let $e_t:\G\ni \g\longmapsto \g(t)\in \R^d$ be the evaluation map, and for $s,t\in\R$ we let $(e_s,e_t):\G\ni\g\longmapsto(\g(s),\g(t))\in\R^d\times\R^d$. Given an interval $I$ of $\R$, we let $\G\lfloor_I:=C(I;\R^d)$, endowed with the topology of uniform convergence on compact subsets of $I$, and we denote by $r^I:\G\ni \g \longmapsto \g\lfloor_I\in \G\lfloor_I$ the restriction map. We use the same notation $e_t$ for the evaluation maps on $\G\lfloor_I$, and $r^J$ for the restriction maps $\G\lfloor_I\to\G\lfloor_J$ when $J\subset I$. When $I=\{t\}$ is a singleton, $\G\lfloor_{\{t\}}$ is identified with $\R^d$.
	
We denote by $\mathcal{M}(\G\lfloor_I)$ the space of positive Borel measures on $\G\lfloor_I$, and by $\mathcal{M}_{\Leb{d}}(\G\lfloor_I)$ the set of those $\eeta\in\mathcal{M}(\G\lfloor_I)$ for which $(e_t)_\#\eeta=\Leb{d}$ for every $t\in I$. 

\medskip
\emph{Time-dependent functions.} Let $I$ be a closed interval. The maps $I\ni t\longmapsto\rho(t,\cdot)\in L^\infty(\R^d)$ which are continuous for the weak-star topology on $L^\infty(\R^d)$ form the space $C(I;w^*\text{-}L^\infty(\R^d))$. Such a map $\rho$ will be written as $\{\rho_t\}_{t\in I}$. For every $t\in I$, $\rho_t:=\rho(t,\cdot)\in L^\infty(\R^d)$ denotes its value at time $t$, and $\rho_t(x)$, for $x\in\R^d$, denotes the value at $x$ of a representative of $\rho_t$. Every $\{\rho_t\}_{t\in I}\in C(I;w^*\text{-}L^\infty(\R^d))$ such that $\sup_{t\in J}\|\rho_t\|_{L^\infty(\R^d)}<+\infty$ for every compact interval $J\subset I$ has a Borel representative $I\times\R^d\ni(t,x)\mapsto\rho(t,x)$ with $\rho(t,\cdot)=\rho_t$ for every $t\in I$. Indeed, letting $\zeta_n$ be a standard mollifier supported in $B_{2^{-n}}$, the functions $(t,x)\mapsto(\rho_t*\zeta_n)(x)$ are continuous on $I\times\R^d$, being continuous in $t$ for fixed $x$ by weak-star continuity and Lipschitz in $x$ locally uniformly in $t$. Hence $\rho(t,x):=\limsup_{n\to+\infty}(\rho_t*\zeta_n)(x)$ is Borel, and it coincides with $\rho_t(x)$ at every Lebesgue point $x$ of $\rho_t$. By item (1) of Definition \ref{def_weak_sol}, every weak solution $\rho\in L^\infty(I\times\R^d)$ admits such a representative, with which we identify it. With this notation, \eqref{eqn_PDE} reads
$$\int_I\int_{\R^d}\rho_t(x)\big(\partial_t\varphi(t,x)+\bb(t,x)\cdot\nabla_x\varphi(t,x)\big)\,dx\,dt=0$$
for every $\varphi\in C^\infty_c(\mathring I\times\R^d)$.
We use the same notation $\rho_t:=\rho(t,\cdot)$ for every map $\rho$ defined on $I\times\R^d$, such as the densities of Lagrangian representations in Definition \ref{def_lagrangian} or the densities $\rho^B$ and $\rho^W$ of Section \ref{sec_example}. When the map depends on further parameters, such as an initial time $s$ or an initial datum $\bar\rho$, these are written as a superscript or in brackets, and the subscript is reserved for the time variable. For instance, in Section \ref{sec_PDE}, $\rho^{\ssigma,s}_t[\bar\rho]$ denotes the value at time $t$ of the solution with initial datum $\bar\rho$ at time $s$ transported by a measure $\ssigma$.

\subsection{Disintegration of measures}
Disintegrations are our main tool to describe how curves are coupled at a given time, and they enter the definition of the Markov property below. We recall their definition and basic properties.

\medskip
Let $X$ and $Y$ be Polish spaces, $\bmu$ a positive Borel measure on $X$, $f:X\to Y$ a Borel map, and let $\nnu:=f_\#\bmu$, which we assume to be $\s$-finite. Then there exists a Borel family $\{\bmu_y:y\in Y\}$ of probability measures on $X$ such that
\begin{enumerate}
\item $\bmu_y$ is concentrated on the level set $E_y:=f^{-1}(y)$ for every $y\in Y$;
\item the measure $\bmu$ can be decomposed as $\bmu=\int_Y\bmu_y\,\nnu(dy)$, which means that
\begin{equation}
\bmu(A)=\int_Y\bmu_y(A)\,\nnu(dy)
\end{equation}
for every Borel set $A$ contained in $X$.
\end{enumerate}
Any family satisfying (1) and (2) is called a \emph{disintegration} of $\bmu$ with respect to $f$ and $\nnu$. The disintegration is essentially unique in the following sense: for any other disintegration $\{\tilde\bmu_y:y\in Y\}$, there holds $\bmu_y=\tilde\bmu_y$ for $\nnu$-a.e.\ $y\in Y$. The above facts are classical, see for instance \cite{Dellacherie_Meyer78}. 
We shall also use the following property of the disintegration:
\begin{equation}
\int_X\phi\,d\bmu=\int_Y\Big[\int_{E_y}\phi\,d\bmu_y\Big]\nnu(dy)\qquad\text{for every Borel function }\phi:X\to[0,+\infty].
\end{equation}

\medskip
In this paper, the map $f$ will always be an evaluation map $e_t:\G\lfloor_I\to\R^d$, a map $(e_s,e_t):\G\lfloor_I\to\R^d\times\R^d$ with $s<t$, or a coordinate projection $\R^d\times\R^d\to\R^d$. 

\medskip
\emph{Disintegration of measures on paths.} Let $I$ be a closed interval, $t\in I$, and $\eeta\in\mathcal{M}_{\Leb{d}}(\G\lfloor_I)$. We denote by $\{\eeta_{t,x}\}_{x\in\R^d}$ a disintegration of $\eeta$ with respect to $e_t$ and $\Leb{d}$. Thus, for every $x\in\R^d$, $\eeta_{t,x}$ is a probability measure on $\G\lfloor_I$ concentrated on $\{\g\in\G\lfloor_I\,:\,\g(t)=x\}$, and we have $\eeta=\int_{\R^d}\eeta_{t,x}\,dx$. In particular, the tensor products appearing in the definition of the Markov operator below are defined for every $x\in\R^d$. For a closed interval $J\subset I$ containing $t$, we set $\eeta^J_{t,x}:=(r^J)_\#\eeta_{t,x}$.

\subsection{Lagrangian representations and the superposition principle}

The following definition introduces Lagrangian representations, which constitute the central object of study of this paper: measures on paths, concentrated on integral curves of a vector field, whose marginals at every time are prescribed.
\begin{definition}\label{def_lagrangian}
		Consider a Borel vector field $\bb:\R\times \R^d\to \R^d$ and a Borel map $\rho:\R\times \R^d\to[0,+\infty)$.
		We shall say that $\eeta\in \mathcal{M}(\G)$ is a Lagrangian representation of the vector field $\rho(1,\bb)$ if
		\begin{enumerate}
	\item	for every $t\in \R$, we have $$(e_t)_\#\eeta=\rho_t\Leb{d};$$
	\item $\eeta$ is concentrated on integral curves of $\bb$, i.e.\ for $\eeta$-a.e.\ $\g\in\G$ and for every $s,t\in \R$, we have
	\begin{equation}\label{eqn_integral_curve}
\g(t)-\g(s)=	\int_s^t\bb(\t,\g(\t))d\t\quad\text{ and } \quad \int_s^t|\bb(\t,\g(\t))|d\t<+\infty.
	\end{equation}
		\end{enumerate}
	The same definition is used for vector fields defined on $I\times\R^d$ and measures on $\G\lfloor_I$, with $s,t\in I$.
	\end{definition}

\medskip
We shall say that a Borel vector field $\bb:I\times\R^d\to\R^d$ satisfies the growth hypothesis on $I$ if it satisfies
\begin{equation}\tag{GH}\label{eqn_GH}
\frac{|\bb|}{1+|x|}\in L^1_{loc}(I;L^1(\R^d))+L^1_{loc}(I;L^\infty(\R^d)),
\end{equation}
i.e.\ if there exist Borel vector fields $\bb_1,\bb_2:I\times\R^d\to\R^d$ with $\bb=\bb_1+\bb_2$, such that the functions $g_1,g_2:I\to[0,+\infty]$ defined for $t\in I$ by
$$g_1(t):=\int_{\R^d}\frac{|\bb_1(t,y)|}{1+|y|}\,dy\qquad\text{and}\qquad g_2(t):=\operatorname*{ess\,sup}_{y\in\R^d}\frac{|\bb_2(t,y)|}{1+|y|}$$
both lie in $L^1_{loc}(I)$. If $\bb$ satisfies \eqref{eqn_GH} on $I$, then it satisfies \eqref{eqn_GH} on every closed subinterval of $I$, and $\bb\in L^1_{loc}(I\times\R^d)$. Indeed, denoting by $B_R$ the closed ball of radius $R$ centred at $0$, we have for every compact interval $J\subset I$ and every $R>0$ that
$$\int_J\int_{B_R}|\bb|\,dx\,dt\leq(1+R)\int_Jg_1\,dt+(1+R)\Leb{d}(B_R)\int_Jg_2\,dt<+\infty.$$
In particular, \eqref{eqn_GH} holds in each of the following cases:
\begin{itemize}
\item $\bb\in L^1_{loc}(I;L^1(\R^d;\R^d))$, with $\bb_2=0$,
\item $\bb\in L^1_{loc}(I;L^\infty(\R^d;\R^d))$, with $\bb_1=0$,
\item there exists $g\in L^1_{loc}(I)$ such that $|\bb(t,x)|\leq g(t)(1+|x|)$ for every $(t,x)\in I\times\R^d$.
\end{itemize}

\medskip
A Borel vector field $\bb:I\times\R^d\to\R^d$ with $\bb\in L^1_{loc}(I\times\R^d;\R^d)$ is said to be \emph{divergence-free} if $\div_x\bb=0$ in the sense of distributions on $\mathring I\times\R^d$, where $\mathring I$ denotes the interior of $I$. Equivalently, $\rho\equiv1$ satisfies \eqref{eqn_PDE}.

\medskip
The following theorem will serve as our main existence result for Lagrangian representations. It can be proved by adapting the argument of Ambrosio and Crippa \cite{AC14}*{Theorem 3.4}, which concerns finite measures on compact time intervals, as explained below.
\begin{theorem}[Superposition principle]\label{thm_superposition}
	Consider a closed interval $I\subset \R$, a Borel vector field $\bb:I\times\R^d\to \R^d$ which satisfies \eqref{eqn_GH} on $I$, and a Borel map $\rho:I\times\R^d\to[0,+\infty)$. Assume that
	\begin{enumerate}
		\item $\rho$ is bounded on $J\times\R^d$ for every compact interval $J\subset I$;
		\item the map $I\ni t\longmapsto \rho_t\in L^\infty(\R^d)$ is continuous for the weak-star topology on $L^\infty(\R^d)$, where $\rho_t:=\rho(t,\cdot)$ (see Section \ref{sec_notation});
		\item we have $\div_{t,x}\big(\rho(1,\bb)\big)=0$ in the sense of distributions on $\mathring I\times\R^d$.
	\end{enumerate}
	Then there exists a Lagrangian representation of $\rho(1,\bb)$.
\end{theorem}

Note that $\rho|\bb|\in L^1_{loc}(I\times\R^d)$ by (1) and \eqref{eqn_GH}, so that (3) makes sense. In other words, Theorem \ref{thm_superposition} applies to every non-negative weak solution of \eqref{eqn_PDE} in the sense of Definition \ref{def_weak_sol}, provided that $\bb$ satisfies \eqref{eqn_GH} on $I$, which Definition \ref{def_weak_sol} does not assume. In particular, it applies to $\rho\equiv1$ when $\bb$ is divergence-free and satisfies \eqref{eqn_GH} on $I$. For finite measures, the superposition principle is due to Ambrosio \cite{Ambrosio04}, see also \cite{AGS08}*{Theorem 8.2.1}. The argument of \cite{AC14}*{Theorem 3.4} needs two modifications to prove Theorem \ref{thm_superposition}. First, the measures $\rho_t\Leb{d}$ have infinite mass. We therefore fix $t_0\in I$, and we apply the compactness argument of \cite{AC14} to the restrictions of the approximating measures on paths to the curves $\g$ with $\g(t_0)\in B_R$, for every $R\in\N$. These restrictions have finite mass, and they satisfy the integrability condition of \cite{AC14}*{Theorem 3.4} by (1) and \eqref{eqn_GH}. Second, when $I$ is unbounded, tightness is obtained on $I\cap[-n,n]$ for every $n\in\N$, and a diagonal argument, as in the proof of Lemma \ref{lem_limit}, provides a limit on $\G\lfloor_I$.

\medskip
Some growth hypothesis cannot be dispensed with. Indeed, consider the smooth divergence-free vector field $\bb:\R^2\to\R^2$ defined by $\bb(x_1,x_2)=(-2x_1x_2,x_2^2)$ for $(x_1,x_2)\in\R^2$, which does not satisfy \eqref{eqn_GH}. Its integral curves starting from $\{x_2\geq1\}$ at time $0$ leave every compact set before time $1$, so that $(1,\bb)$ admits no Lagrangian representation on $[0,1]$.

\medskip
The following results of Ambrosio \cite{Ambrosio04} are the uniqueness results which we shall use on intervals free of singular times. We state them in the form needed here.
\begin{theorem}[Ambrosio]\label{thm_ambrosio}
	Let $J\subset\R$ be a compact interval, and let $\bb:J\times\R^d\to\R^d$ be a divergence-free Borel vector field which satisfies \eqref{eqn_GH} on $J$ and lies in $L^1(J;BV_{loc}(\R^d;\R^d))$. Then the following hold.
	\begin{enumerate}
		\item For every $\bar\rho\in L^\infty(\R^d)$, there exists at most one weak solution on $J$ with initial datum $\bar\rho$, in the sense of Definition \ref{def_weak_sol}.
		\item There exists a unique Lagrangian representation $\bar\eeta$ of $(1,\bb)$ on $J$, and for every $t\in J$, there exists a Borel family $\{\bar\g_{t,x}\}_{x\in\R^d}$ in $\G\lfloor_J$ such that $\{\ddelta_{\bar\g_{t,x}}\}_{x\in\R^d}$ is a disintegration of $\bar\eeta$ with respect to $e_t$ and $\Leb{d}$. For every $s,t\in J$, the map $\R^d\ni x\mapsto\bar\g_{t,x}(s)$ is the value at time $s$ of the regular Lagrangian flow of $\bb$ starting at time $t$.
	\end{enumerate}
\end{theorem}
Here, a \emph{regular Lagrangian flow} of $\bb$ starting at time $t\in J$ is a Borel map $X:J\times\R^d\to\R^d$ such that, for $\Leb{d}$-a.e.\ $x\in\R^d$, the curve $X(\cdot,x)$ is an integral curve of $\bb$ with $X(t,x)=x$, and such that $X(s,\cdot)_\#\Leb{d}\leq C\Leb{d}$ for every $s\in J$ and some constant $C$, see \cite{AC14}. 
\subsection{Concatenation and the Markov property}
Let $I_1,I_2$ be closed intervals with $I_1\cap I_2=\{t\}$ and $t_1\leq t_2$ for all $(t_1,t_2)\in I_1\times I_2$. The concatenation map
$$c_t:\{(\g_1,\g_2)\in \G\lfloor_{I_1}\times\G\lfloor_{I_2}\;:\;\g_1(t)=\g_2(t)\}\longrightarrow \G\lfloor_{I_1\cup I_2}$$
sends $(\g_1,\g_2)$ to the path equal to $\g_1$ on $I_1$ and to $\g_2$ on $I_2$. It is a homeomorphism onto $\G\lfloor_{I_1\cup I_2}$. Given $x\in\R^d$ and probability measures $\aalpha$ on $\G\lfloor_{I_1}$ and $\bbeta$ on $\G\lfloor_{I_2}$ concentrated on paths taking the value $x$ at time $t$, we set
$$\aalpha\otimes_{(t,x)}\bbeta:=(c_t)_\#(\aalpha\times\bbeta),$$
which we call the tensor product of $\aalpha$ and $\bbeta$ at $(t,x)$. The tensor product is bilinear, and commutes with restrictions: for every closed interval $J\ni t$, we have
\begin{equation*}
(r^{J})_\#(\aalpha\otimes_{(t,x)}\bbeta)=(r^{J\cap I_1})_\#\aalpha\otimes_{(t,x)}(r^{J\cap I_2})_\#\bbeta.
\end{equation*}

\medskip
	Given $\eeta\in \mathcal{M}_{\Leb{d}}(\G\lfloor_I)$ and $t\in I$, we define the Markov operator at time $t$ by
	 \begin{equation}
	 M_t(\eeta):=\int_{\R^d}\eeta^{(-\infty,t]\cap I}_{t,x}\otimes_{(t,x)}\eeta^{[t,+\infty)\cap I}_{t,x}\,dx\in \mathcal{M}_{\Leb{d}}(\G\lfloor_I),
	 \end{equation}
which does not depend on the choice of the disintegration.

The following definition introduces the Markov property, which is the selection criterion proposed in this paper: it requires that, conditionally on the position at any given time, the past and the future of a curve be independent.
	\begin{definition}\label{def_markov}
		We shall say that a measure $\eeta\in \mathcal{M}_{\Leb{d}}(\G\lfloor_I)$ satisfies the Markov property, or is \emph{Markovian}, if $M_t(\eeta)=\eeta$ for every $t\in I$.
	\end{definition}

\medskip
In probabilistic terms, let $t\in I$ and $x\in\R^d$. The probability measure $\eeta_{t,x}$ is a version of the conditional law of a curve $\g$ distributed according to $\eeta$, given that $\g(t)=x$. Similarly, $\eeta^{(-\infty,t]\cap I}_{t,x}$ and $\eeta^{[t,+\infty)\cap I}_{t,x}$ are the conditional laws of its past and of its future. The measure $M_t(\eeta)$ has the same one-time marginals as $\eeta$, and the same conditional laws of the past and of the future given the position at time $t$. However, under $M_t(\eeta)$, the past and the future are conditionally independent given the position at time $t$. Thus $\eeta$ satisfies the Markov property if and only if, at every time, the past and the future of a curve are conditionally independent given its present position, as for a Markov process. 

\medskip
Equivalently, by uniqueness of the disintegration, $\eeta$ satisfies the Markov property if and only if for every $t\in I$ and $\Leb{d}$-a.e.\ $x\in\R^d$, we have
\begin{equation*}
\eeta_{t,x}=\eeta^{(-\infty,t]\cap I}_{t,x}\otimes_{(t,x)}\eeta^{[t,+\infty)\cap I}_{t,x}.
\end{equation*}

\medskip
Since restrictions commute with disintegrations and with concatenations, if $\eeta$ satisfies the Markov property, then so does $(r^J)_\#\eeta$ for every closed interval $J\subset I$.

\medskip
We shall repeatedly use the following elementary fact. Let $\mathscr{G}_I$ be the family of cylinder sets
$$\{\g\in \G\lfloor_I\;:\;\g(t_1)\in Q_1,\dots,\g(t_n)\in Q_n\},$$
where $n\geq1$ is an integer, $t_1,\dots,t_n\in I$ are not necessarily distinct, and $Q_1,\dots,Q_n$ are cubes in $\R^d$. When $I$ has non-empty interior, we may further require $t_1,\dots,t_n$ to lie in the interior of $I$. Then $\mathscr{G}_I$ is stable under finite intersections and generates the Borel $\s$-algebra of $\G\lfloor_I$. Fix $t_0\in I$, lying in the interior of $I$ when the latter is non-empty, and set $E_k:=\{\g\in\G\lfloor_I\,:\,\g(t_0)\in(-k-1,k+1)^d\}$ for $k\in\N$. The sets $E_k$ belong to $\mathscr{G}_I$ and increase to $\G\lfloor_I$. Therefore, the $\pi$--$\lambda$ theorem yields the following uniqueness property:
\begin{itemize}
\item[($\pi$--$\lambda$)]\customlabel{pi_lambda}{$\pi$--$\lambda$}For two measures to coincide on $\G\lfloor_I$, it suffices that they coincide on $\mathscr{G}_I$ and are finite on $E_k$ for every $k\in\N$.
\end{itemize}
This applies in particular to finite measures, and to measures $\eeta\in\mathcal{M}_{\Leb{d}}(\G\lfloor_I)$, for which $\eeta(E_k)=(2k+2)^d$ for every $k\in\N$.
The family $\mathscr{G}_I$ is defined in the same way when $I$ is an open interval, and the above properties hold with the same proofs.
\section{Proof of Theorem \ref{thm_main}}\label{sec_proof_main}
In this section, we prove Theorem \ref{thm_main}. We first treat intervals whose interior contains no singular time (Theorem \ref{thm_unique_lagrang_rep}). We then show how Markovian measures on adjacent intervals are glued (Lemma \ref{lem_markov_unique}), and how they pass to the limit at accumulation points of singular times (Lemma \ref{lem_limit}). We conclude with an induction principle over closed countable sets (Lemma \ref{lem_induction}).

\subsection{Intervals free of singular times}

The following theorem is the basic building block of the proof of Theorem \ref{thm_main}: on an interval whose interior contains no singular time, incompressibility alone singles out a unique Lagrangian representation, which is automatically Markovian.
\begin{theorem}\label{thm_unique_lagrang_rep}
	Consider a closed interval $I$, and a divergence-free Borel vector field $\bb:I\times \R^d\to \R^d$. Assume that $\bb$ satisfies \eqref{eqn_GH} on $I$, and that $$\bb\in L^1_{loc}(\mathring{I};BV_{loc}(\R^d;\R^d)).$$ Then there exists a unique Lagrangian representation $\eeta$ of $(1,\bb)$, which further satisfies the Markov property. Moreover, for every $t\in\mathring I$, there exists a Borel family $\{\g_{t,x}\}_{x\in\R^d}$ in $\G\lfloor_I$ such that $\{\ddelta_{\g_{t,x}}\}_{x\in\R^d}$ is a disintegration of $\eeta$ with respect to $e_t$ and $\Leb{d}$.
\end{theorem}
\begin{proof}
Existence follows from Theorem \ref{thm_superposition}. We give the proof when $I=[a,c]$ with $a<c$ real. When one or both endpoints of $I$ are infinite, the same proof applies, the sequences $(a_n)_{n\in\N}$ and $(c_n)_{n\in\N}$ of Step 2 being chosen with $a_n\downarrow-\infty$ or $c_n\uparrow+\infty$ accordingly.

\vspace{\baselineskip}
1. Let us prove uniqueness. For every $a',c'\in (a,c)$ with $a'<c'$, we have $\bb\lfloor_{[a',c']}\in L^1([a',c'];BV_{loc}(\R^d;\R^d))$, and $\bb\lfloor_{[a',c']}$ satisfies \eqref{eqn_GH} on $[a',c']$, so that by Theorem \ref{thm_ambrosio}(2) there exists a unique Lagrangian representation of $(1,\bb\lfloor_{[a',c']})$, which we denote by $\bar\eeta^{[a',c']}$. Moreover, by the same theorem, for every $t\in [a',c']$, there exists a Borel family of curves $\{\bar\g_{t,x}^{[a',c']}\}_{x\in \R^d}$ in $\G\lfloor_{[a',c']}$ such that $\{\ddelta_{\bar\g_{t,x}^{[a',c']}}\}_{x\in\R^d}$ is a disintegration of $\bar\eeta^{[a',c']}$ with respect to $e_t$ and $\Leb{d}$.

Let now $\eeta$ be a Lagrangian representation of $(1,\bb)$, and observe that $(r^{[a',c']})_\#\eeta$ is a Lagrangian representation of $(1,\bb\lfloor_{[a',c']})$, so that $(r^{[a',c']})_\#\eeta=\bar\eeta^{[a',c']}$ by uniqueness. Let $A\in\mathscr{G}_{[a,c]}$ be a cylinder set whose times $t_1,\dots,t_n$ lie in $(a,c)$, and choose $a'\in(a,\min_{i\in\{1,\dots,n\}} t_i)$ and $c'\in(\max_{i\in\{1,\dots,n\}} t_i,c)$. Writing $A=(r^{[a',c']})^{-1}(A')$ for the corresponding cylinder set $A'$ in $\G\lfloor_{[a',c']}$, we get $$\eeta(A)=(r^{[a',c']})_\#\eeta(A')=\bar\eeta^{[a',c']}(A'),$$
which does not depend on $\eeta$. By \eqref{pi_lambda}, $\eeta$ is uniquely determined.

\vspace{\baselineskip}
2. Let us now prove that for every $t\in (a,c)$, the disintegration of $\eeta$ at time $t$ is given by Dirac masses. Let $\{\eeta_{t,x}\}_{x\in \R^d}$ be a disintegration of $\eeta$ with respect to $e_t$ and $\Leb{d}$, and let $(a_n)_{n\in\N}$ and $(c_n)_{n\in\N}$ be sequences in $(a,c)$ such that $a_n\downarrow a$, $c_n\uparrow c$, and $t\in[a_n,c_n]$ for every $n\in\N$. For every $n\in\N$, both $\{(r^{[a_n,c_n]})_\#\eeta_{t,x}\}_{x\in\R^d}$ and $\{\ddelta_{\bar\g_{t,x}^{[a_n,c_n]}}\}_{x\in\R^d}$ are disintegrations of $(r^{[a_n,c_n]})_\#\eeta=\bar\eeta^{[a_n,c_n]}$ with respect to $e_t$ and $\Leb{d}$, by Step 1. Hence, by uniqueness of the disintegration, for every $n\in\N$ there exists an $\Leb{d}$-negligible Borel set $N_n\subset\R^d$ such that for every $x\in\R^d\backslash N_n$, we have
\begin{equation*}
(r^{[a_n,c_n]})_\#\eeta_{t,x}=\ddelta_{\bar\g_{t,x}^{[a_n,c_n]}}.
\end{equation*}
Let $N:=\bigcup_{n\in\N}N_n$, which is $\Leb{d}$-negligible, so that the above identity holds for every $x\in\R^d\backslash N$ and every $n\in\N$.
In particular, for $x\in\R^d\backslash N$ and $m,n\in\N$ with $m\geq n$, we have
\begin{equation*}
r^{[a_n,c_n]}\bar\g_{t,x}^{[a_m,c_m]}=\bar\g_{t,x}^{[a_n,c_n]},
\end{equation*}
so that there exists a unique continuous path $\tilde\g_{t,x}:(a,c)\to\R^d$ whose restriction to $[a_n,c_n]$ is $\bar\g_{t,x}^{[a_n,c_n]}$ for every $n\in\N$. The probability measure $\eeta_{t,x}$ is concentrated on the set of paths in $\G\lfloor_{[a,c]}$ whose restriction to $(a,c)$ is $\tilde\g_{t,x}$. Since paths in $\G\lfloor_{[a,c]}$ are continuous up to $a$ and $c$, this set contains at most one element, and it is non-empty since $\eeta_{t,x}$ is a probability measure. Denoting this element by $\g_{t,x}$, we have $\eeta_{t,x}=\ddelta_{\g_{t,x}}$, and in particular $\g_{t,x}(t)=x$, for every $x\in\R^d\backslash N$. For $x\in N$, we let $\g_{t,x}$ be the constant path equal to $x$. Then $\R^d\ni x\mapsto \g_{t,x}$ is Borel, since $N$ is Borel and since the restrictions of this map to $[a_n,c_n]$ are Borel on $\R^d\backslash N$ for every $n\in\N$. Moreover, $\g_{t,x}(t)=x$ for every $x\in\R^d$, and $\ddelta_{\g_{t,x}}=\eeta_{t,x}$ for $\Leb{d}$-a.e.\ $x\in\R^d$, so that $\{\ddelta_{\g_{t,x}}\}_{x\in\R^d}$ is a disintegration of $\eeta$ with respect to $e_t$ and $\Leb{d}$.

\vspace{\baselineskip}
3. Let us prove the Markov property. For $t\in(a,c)$ and $x\in\R^d\backslash N$, we have $$\eeta_{t,x}=\ddelta_{\g_{t,x}}=\ddelta_{r^{[a,t]}\g_{t,x}}\otimes_{(t,x)}\ddelta_{r^{[t,c]}\g_{t,x}}=\eeta^{[a,t]}_{t,x}\otimes_{(t,x)}\eeta^{[t,c]}_{t,x},$$ so that $M_t(\eeta)=\eeta$. For $t=a$, the space $\G\lfloor_{[a,a]}$ is identified with $\R^d$, as in Section \ref{sec_prelim}, and $\eeta^{[a,a]}_{a,x}=\ddelta_x$, so that $M_a(\eeta)=\eeta$ trivially. The same holds for $t=c$.
\end{proof}

\subsection{Gluing and passage to the limit}

The next lemma is the key step in the proof of Theorem \ref{thm_main}: Markovian Lagrangian representations on two adjacent intervals can be glued in a unique way into a Markovian Lagrangian representation on their union, namely by the product coupling at the common endpoint.
\begin{lemma}\label{lem_markov_unique}
	Let $-\infty\leq a_1<t<a_2\leq+\infty$, and let $I_1:=[a_1,t]$ and $I_2:=[t,a_2]$. Let $\eeta^1\in \mathcal{M}_{\Leb{d}}(\G\lfloor_{I_1})$ and $\eeta^2\in \mathcal{M}_{\Leb{d}}(\G\lfloor_{I_2})$ both satisfy the Markov property. Then there exists a unique element $\eeta$ in $\mathcal{M}_{\Leb{d}}(\G\lfloor_{I_1\cup I_2})$ satisfying the Markov property, and such that
	\begin{equation}
	(r^{I_1})_\#\eeta=\eeta^1\quad\text{ and }\quad (r^{I_2})_\#\eeta=\eeta^2.
	\end{equation}
	Furthermore, for every disintegration $\{\eeta^1_{t,x}\}_{x\in\R^d}$ (resp.\ $\{\eeta^2_{t,x}\}_{x\in\R^d}$)  of $\eeta^1$ (resp.\ $\eeta^2$) with respect to $e_{t}$ and $\Leb{d}$, we have
	\begin{equation}\label{eqn_glued}
	\eeta=\int_{\R^d}\eeta_{t,y}^1\otimes_{(t,y)}\eeta_{t,y}^2\,dy.
	\end{equation}
\end{lemma}
\begin{proof}
	Let $\{\eeta^1_{t,x}\}_{x\in\R^d}$ (resp.\ $\{\eeta^2_{t,x}\}_{x\in\R^d}$) be a disintegration of $\eeta^1$ (resp.\ $\eeta^2$) with respect to $e_{t}$ and $\Leb{d}$.
	Define $\eeta$ by \eqref{eqn_glued}. Since restrictions commute with concatenations, we have $(r^{I_1})_\#\eeta=\int\eeta^1_{t,y}dy=\eeta^1$ and $(r^{I_2})_\#\eeta=\eeta^2$. In particular $\eeta\in\mathcal{M}_{\Leb{d}}(\G\lfloor_{I_1\cup I_2})$.

\vspace{\baselineskip}
	1. Let us prove that $\eeta$ satisfies the Markov property. The Markov property at time $t$ follows from \eqref{eqn_glued}. Let $s\in I_1$ with $s<t$.
	 Define the canonical projections
	 \begin{equation*}
	 \begin{split}
	 &q_1:\R^d\times \R^d\ni (x,y)\longmapsto x\in \R^d,\\
	& q_2: \R^d\times \R^d\ni (x,y)\longmapsto y\in\R^d.
	 \end{split}
	 \end{equation*}
	 Let $\nnu:=(e_s,e_t)_\#\eeta=(e_s,e_t)_\#\eeta^1$, whose marginals are both $\Leb{d}$, let $\{\nnu^1_x\}_{x\in\R^d}$ (resp.\ $\{\nnu^2_y\}_{y\in\R^d}$) be a disintegration of $\nnu$ with respect to $q_1$ (resp.\ $q_2$) and $\Leb{d}$, and let $\{\eeta^1_{s,x;t,y}\}_{(x,y)\in \R^d\times \R^d}$ be a disintegration of $\eeta^1$ with respect to $(e_s,e_t)$ and $\nnu$. Observe that, for $\Leb{d}$-a.e.\ $x\in\R^d$ and $\Leb{d}$-a.e.\ $y\in\R^d$ respectively, we have
	 \begin{equation}\label{eqn_disint_two_times}
	 \eeta^1_{s,x}=\int_{\R^d}\eeta_{s,x;t,y}^1\,\nnu^1_x(dy)\qquad\text{and}\qquad \eeta^1_{t,y}=\int_{\R^d}\eeta_{s,x;t,y}^1\,\nnu^2_y(dx).
	 \end{equation}

By the Markov property of $\eeta^1$ at time $s$ and by \eqref{eqn_disint_two_times}, we have
\begin{equation*}
\begin{split}
\eeta^1=M_s(\eeta^1)&=\int_{\R^d}\eeta_{s,x}^{1,[a_1,s]}\otimes_{(s,x)}\eeta_{s,x}^{1,[s,t]}dx\\
&=\int_{\R^d}\eeta_{s,x}^{1,[a_1,s]}\otimes_{(s,x)}\Big[\int_{\R^d}\eeta_{s,x;t,y}^{1,[s,t]}\nnu^1_x(dy)\Big]dx,
\end{split}
\end{equation*}
and by bilinearity of the tensor product, we find that
\begin{equation*}
\eeta^1=\int_{\R^d\times \R^d}\eeta_{s,x}^{1,[a_1,s]}\otimes_{(s,x)}\eeta_{s,x;t,y}^{1,[s,t]}\nnu(dx,dy).
\end{equation*}
Since each $\eeta_{s,x}^{1,[a_1,s]}\otimes_{(s,x)}\eeta_{s,x;t,y}^{1,[s,t]}$ is a probability measure concentrated on $\{\g(s)=x,\,\g(t)=y\}$, the family
\begin{equation*}
\{\eeta_{s,x}^{1,[a_1,s]}\otimes_{(s,x)}\eeta_{s,x;t,y}^{1,[s,t]}\}_{(x,y)\in \R^d\times \R^d}
\end{equation*}
is a disintegration of $\eeta^1$ with respect to $(e_s, e_t)$ and $\nnu$. By uniqueness of the disintegration, we deduce that for $\nnu$-a.e.\ $(x,y)\in\R^d\times\R^d$, we have
\begin{equation}\label{eqn_conditional_markov}
\eeta^1_{s,x;t,y}=\eeta_{s,x}^{1,[a_1,s]}\otimes_{(s,x)}\eeta_{s,x;t,y}^{1,[s,t]}.
\end{equation}
Now, by \eqref{eqn_disint_two_times} and \eqref{eqn_conditional_markov}, we have
\begin{equation*}
\begin{split}
\eeta&=\int_{\R^d}\eeta^{1}_{t,y}\otimes_{(t,y)}\eeta_{t,y}^{2}dy
=\int_{\R^d}\Big[\int_{\R^d}\eeta_{s,x;t,y}^{1}\nnu^2_y(dx)\Big]\otimes_{(t,y)}\eeta_{t,y}^{2}dy\\
&=\int_{\R^d}\Big[\int_{\R^d}\eeta_{s,x}^{1,[a_1,s]}\otimes_{(s,x)}\eeta_{s,x;t,y}^{1,[s,t]}\nnu^2_y(dx)\Big]\otimes_{(t,y)}\eeta_{t,y}^{2}dy \\
&=\int_{\R^d\times\R^d}\eeta_{s,x}^{1,[a_1,s]}\otimes_{(s,x)} \eeta_{s,x;t,y}^{1,[s,t]}\otimes_{(t,y)}\eeta_{t,y}^2\nnu(dx,dy).
\end{split}
\end{equation*}
From the latter and from bilinearity of the tensor product, we deduce that
\begin{equation*}
\eeta=\int_{\R^d}\eeta_{s,x}^{1,[a_1,s]}\otimes_{(s,x)}\kkappa_x\,dx,\qquad \kkappa_x:=\int_{\R^d}\eeta_{s,x;t,y}^{1,[s,t]}\otimes_{(t,y)}\eeta_{t,y}^2\nnu^1_x(dy)\quad\text{for }x\in\R^d.
\end{equation*}
For every $x\in\R^d$, $\kkappa_x$ is a probability measure on $\G\lfloor_{[s,a_2]}$ concentrated on paths taking the value $x$ at time $s$. Hence $\{\eeta_{s,x}^{1,[a_1,s]}\otimes_{(s,x)}\kkappa_x\}_{x\in\R^d}$ is a disintegration of $\eeta$ with respect to $e_s$ and $\Leb{d}$, whose restrictions to $[a_1,s]$ and $[s,a_2]$ are $\eeta_{s,x}^{1,[a_1,s]}$ and $\kkappa_x$. Therefore we have
\begin{equation*}
\eeta_{s,x}=\eeta_{s,x}^{[a_1,s]}\otimes_{(s,x)}\eeta_{s,x}^{[s,a_2]}\qquad\text{for $\Leb{d}$-a.e.\ $x\in\R^d$},
\end{equation*}
that is, $\eeta=M_s(\eeta)$. A symmetric argument shows the same whenever $s\in I_2$. Hence $\eeta$ satisfies the Markov property.

\vspace{\baselineskip}
2. To see uniqueness, let $\eeta$ satisfy the Markov property, $(r^{I_1})_\#\eeta=\eeta^1$ and $(r^{I_2})_\#\eeta=\eeta^2$, and let $\{\eeta_{t,y}\}_{y\in\R^d}$ be a disintegration of $\eeta$ with respect to $e_t$ and $\Leb{d}$. Then $\{(r^{I_1})_\#\eeta_{t,y}\}_{y\in\R^d}$ and $\{(r^{I_2})_\#\eeta_{t,y}\}_{y\in\R^d}$ are disintegrations of $\eeta^1$ and $\eeta^2$, whence for $\Leb{d}$-a.e.\ $y\in\R^d$, we have $(r^{I_1})_\#\eeta_{t,y}=\eeta^1_{t,y}$ and $(r^{I_2})_\#\eeta_{t,y}=\eeta^2_{t,y}$, and therefore we have
\begin{equation*}
\eeta=M_t(\eeta)=\int_{\R^d}\eeta^1_{t,y}\otimes_{(t,y)}\eeta^2_{t,y}dy.
\end{equation*}
This proves the lemma.
\end{proof}

The next lemma allows us to construct a Markovian Lagrangian representation on $[s,t]$ from Markovian Lagrangian representations on the compact subintervals of $(s,t)$. Its main point concerns the endpoints. When singular times accumulate at $s$, as for $s=0$ and $D=\{0\}\cup\{1/(n+1)\,:\,n\in\N\}$, the construction only produces a measure on curves defined on $(s,t)$. We must then show that almost every such curve has a limit at $s$ and that no mass escapes to infinity as time decreases to $s$, which relies on \eqref{eqn_GH} holding up to $s$.

\begin{lemma}\label{lem_limit}
Let $s,t\in[-\infty,+\infty]$ with $s<t$, let $I:=[s,t]$, and let $\bb:I\times\R^d\to\R^d$ be a Borel vector field which satisfies \eqref{eqn_GH} on $I$. Assume that, for every compact interval $J\subset(s,t)$ with non-empty interior, there exists a unique Lagrangian representation $\eeta^J$ of $(1,\bb\lfloor_J)$ satisfying the Markov property. Then there exists a Lagrangian representation $\eeta$ of $(1,\bb)$ satisfying the Markov property, and such that $(r^J)_\#\eeta=\eeta^J$ for every compact interval $J\subset(s,t)$ with non-empty interior.
\end{lemma}
\begin{proof}
Let $O:=(s,t)$, and recall that $\G\lfloor_O=C(O;\R^d)$ is endowed with the topology of uniform convergence on compact subsets of $O$, for which it is a Polish space.

\vspace{\baselineskip}
1. Let us prove consistency. For all compact intervals $J'\subset J\subset O$ with non-empty interior, the measure $(r^{J'})_\#\eeta^J$ is a Lagrangian representation of $(1,\bb\lfloor_{J'})$ satisfying the Markov property, whence by uniqueness we have
\begin{equation}\label{eqn_consistency}
(r^{J'})_\#\eeta^J=\eeta^{J'}.
\end{equation}

\vspace{\baselineskip}
2. Let us construct a measure on $\G\lfloor_O$. Choose a non-increasing sequence $(s_n)_{n\in\N}$ and a non-decreasing sequence $(t_n)_{n\in\N}$ in $O$, such that $s_0<t_0$, $s_n\to s$ and $t_n\to t$ as $n\to+\infty$, and set $I_n:=[s_n,t_n]$ and $\eeta^n:=\eeta^{I_n}$ for $n\in\N$. Note that every compact subset of $O$ is contained in $I_n$ for $n\in\N$ large enough, and set $\tau:=s_0$, so that $\tau\in I_n$ for every $n\in\N$. The time $\tau$ serves as a common reference time for all the measures $\eeta^n$. Since $\tau$ belongs to every $I_n$, the position $\g(\tau)$ of a curve is defined under each $\eeta^n$. This allows us to localise all the measures $\mmu_n$ below on the same set of curves, namely those passing through a given cube at time $\tau$. Such a localisation is needed because the measures $\mmu_n$ have infinite mass. Any time in $I_0$ would do, and we take the left endpoint of $I_0$ for definiteness. For every $n\in\N$, define the extension map $E^n:\G\lfloor_{I_n}\to\G\lfloor_O$ by setting, for $\g\in\G\lfloor_{I_n}$ and $u\in O$,
\begin{equation*}
E^n( \g )(u)=
\begin{cases}
\g(u), &\text{if $u\in I_n$},\\
\g(s_n), &\text{if $u\leq s_n$},\\
\g(t_n), &\text{if $u\geq t_n$},
\end{cases}
\end{equation*}
which is continuous, and set $\mmu_n:=(E^n)_\#\eeta^n$. Fix $k\in\N$, let $K_k:=\{\g\in\G\lfloor_O\,:\,\g(\tau)\in[-k,k]^d\}$, which is closed, and consider the finite measures $\mmu_n\lfloor_{K_k}$, $n\in\N$, which all have mass $(2k)^d$.

We claim that the sequence $(\mmu_n\lfloor_{K_k})_{n\in\N}$ is tight. Indeed, for all $T,n\in\N$ with $n\geq T$, we have $r^{I_T}\circ E^n=r^{I_T}$ on $\G\lfloor_{I_n}$ and $\tau\in I_T$, so that by \eqref{eqn_consistency} we have
\begin{equation*}
(r^{I_T})_\#(\mmu_n\lfloor_{K_k})=\eeta^{T}\lfloor_{\{\g(\tau)\in[-k,k]^d\}},
\end{equation*}
which does not depend on $n\in\N$, $n\geq T$. Hence for every $\e>0$ and $T\in\N$ there exists a compact set $\mathcal{K}_T\subset\G\lfloor_{I_T}$ such that
\begin{equation*}
\mmu_n\lfloor_{K_k}\big(\G\lfloor_O\backslash(r^{I_T})^{-1}(\mathcal{K}_T)\big)\leq \e2^{-T-1}\qquad\text{for every }n\in\N.
\end{equation*}
Here, for the finitely many $n\in\N$ with $n<T$, we use that each finite Borel measure on a Polish space is tight. The set
\begin{equation*}
\mathcal{K}:=\bigcap_{T\in\N}(r^{I_T})^{-1}(\mathcal{K}_T)
\end{equation*}
is closed, and it is compact in $\G\lfloor_O$ by a diagonal argument, since every compact subset of $O$ is contained in some $I_T$. Moreover, $\mmu_n\lfloor_{K_k}(\G\lfloor_O\backslash\mathcal{K})\leq\e$ for every $n\in\N$.

By Prokhorov's theorem, a subsequence of $(\mmu_n\lfloor_{K_k})_{n\in\N}$ converges narrowly to a finite measure $\mmu^k$ on $\G\lfloor_O$. Since restriction maps are continuous, and since the sequence $((r^{I_T})_\#(\mmu_n\lfloor_{K_k}))_{n\in\N}$ is eventually constant, we have
\begin{equation*}
(r^{I_T})_\#\mmu^k=\eeta^{T}\lfloor_{\{\g(\tau)\in[-k,k]^d\}}\qquad\text{for every }T\in\N.
\end{equation*}
Since every cylinder set in $\mathscr{G}_O$ only involves finitely many times, which lie in $I_T$ for $T\in\N$ large enough, the values of $\mmu^k$ on $\mathscr{G}_O$ are determined, and so is its total mass $(2k)^d$. By \eqref{pi_lambda}, applied on the open interval $O$, the finite measure $\mmu^k$ is determined. In particular, the whole sequence $(\mmu_n\lfloor_{K_k})_{n\in\N}$ converges narrowly to $\mmu^k$. Moreover, we have $\mmu^{k+1}\lfloor_{K_k}=\mmu^k$ for every $k\in\N$: indeed, given $A\in\mathscr{G}_O$, choose $T\in\N$ such that the times of $A$ lie in $I_T$, and write $A=(r^{I_T})^{-1}(A')$. Since $\tau\in I_T$, we have $A\cap K_k=(r^{I_T})^{-1}(A'\cap\{\g(\tau)\in[-k,k]^d\})$, so that $\mmu^{k+1}(A\cap K_k)=\eeta^T(A'\cap\{\g(\tau)\in[-k,k]^d\})=\mmu^k(A)$, and the two finite measures $\mmu^{k+1}\lfloor_{K_k}$ and $\mmu^k$, which have the same mass $(2k)^d$, coincide by \eqref{pi_lambda}. We may therefore define
\begin{equation*}
\tilde\eeta:=\lim_{k\to+\infty}\mmu^k=\sup_{k\in\N}\mmu^k\in\mathcal{M}(\G\lfloor_O),
\end{equation*}
which satisfies
\begin{equation*}
(r^{I_n})_\#\tilde\eeta=\eeta^n\qquad\text{for every }n\in\N.
\end{equation*}
In particular, $(e_u)_\#\tilde\eeta=\Leb{d}$ for every $u\in O$, and $\tilde\eeta$ is concentrated on curves $\g\in\G\lfloor_O$ satisfying \eqref{eqn_integral_curve} for all $s',t'\in O$. If $s=-\infty$ and $t=+\infty$, then $O=I$, and we set $\eeta:=\tilde\eeta$ and proceed to Step 4.

\vspace{\baselineskip}
3. Let us extend the curves to the endpoints of $I$. We treat the left endpoint $s$, assuming that $s>-\infty$. The argument below only uses that $\tau$ is a point of $O$. If $t<+\infty$, the right endpoint $t$ is treated in the same way, with the right endpoint $t_0$ of $I_0$ in place of $\tau$. Namely, we replace $(s,\tau]$ by $[t_0,t)$, take $u=t_0$ in \eqref{eqn_gronwall}, and let $v\uparrow t$ instead of $v\downarrow s$. Let $\bb_1,\bb_2,g_1,g_2$ be as in \eqref{eqn_GH}. Since $[s,\tau]$ is a compact subinterval of $I$, the functions $g_1$ and $g_2$ lie in $L^1(s,\tau)$. Since $(e_u)_\#\tilde\eeta=\Leb{d}$ for every $u\in(s,\tau]$, Tonelli's theorem gives
\begin{equation}\label{eqn_b1_integrable}
\int_{\G\lfloor_O}\int_s^{\tau}\frac{|\bb_1(u,\g(u))|}{1+|\g(u)|}\,du\,\tilde\eeta(d\g)=\int_s^{\tau}g_1(u)\,du<+\infty,
\end{equation}
and, since for every $u\in(s,\tau]$ the set $N_u:=\{x\in\R^d\,:\,|\bb_2(u,x)|>g_2(u)(1+|x|)\}$ is $\Leb{d}$-negligible, it also gives
\begin{equation*}
\int_{\G\lfloor_O}\int_s^{\tau}\chi_{N_u}(\g(u))\,du\,\tilde\eeta(d\g)=\int_s^{\tau}\Leb{d}(N_u)\,du=0.
\end{equation*}
Hence, for $\tilde\eeta$-a.e.\ $\g\in\G\lfloor_O$, the function $h_\g:(s,\tau]\to[0,+\infty]$ defined for $u\in(s,\tau]$ by
\begin{equation*}
h_\g(u):=\frac{|\bb_1(u,\g(u))|}{1+|\g(u)|}+g_2(u)
\end{equation*}
lies in $L^1(s,\tau)$, and $|\bb(u,\g(u))|\leq h_\g(u)(1+|\g(u)|)$ for $\Leb{1}$-a.e.\ $u\in(s,\tau]$. For such $\g$ and for all $u,v\in(s,\tau]$, we have by \eqref{eqn_integral_curve} that
\begin{equation*}
1+|\g(v)|\leq 1+|\g(u)|+\Big|\int_u^v h_\g(w)\big(1+|\g(w)|\big)dw\Big|,
\end{equation*}
and Gronwall's lemma gives
\begin{equation}\label{eqn_gronwall}
1+|\g(v)|\leq \big(1+|\g(u)|\big)\exp\Big(\int_s^{\tau}h_\g(w)\,dw\Big)\qquad\text{for all }u,v\in(s,\tau].
\end{equation}
Taking $u=\tau$, we deduce that $\g$ is bounded on $(s,\tau]$, so that $\int_s^{\tau}|\bb(w,\g(w))|dw<+\infty$, and therefore, by \eqref{eqn_integral_curve}, $\g(v)=\g(\tau)-\int_v^{\tau}\bb(w,\g(w))dw$ has a limit as $v\downarrow s$.

Thus $\tilde\eeta$ is concentrated on the image of the restriction map $r^O:\G\lfloor_I\to\G\lfloor_O$. This map is continuous and injective, so that, by the Lusin--Souslin theorem, its image is a Borel subset of $\G\lfloor_O$ and $r^O$ is a Borel isomorphism onto its image. We may therefore define $\eeta:=((r^O)^{-1})_\#\tilde\eeta\in\mathcal{M}(\G\lfloor_I)$, which satisfies $(r^O)_\#\eeta=\tilde\eeta$. Note that \eqref{eqn_gronwall} holds for $\eeta$-a.e.\ $\g\in\G\lfloor_I$ and all $u,v\in[s,\tau]$, by continuity of $\g$.

\vspace{\baselineskip}
4. Let us prove that $\eeta$ is a Lagrangian representation of $(1,\bb)$. First, for $\eeta$-a.e.\ $\g\in\G\lfloor_I$, \eqref{eqn_integral_curve} holds for all $s',t'\in O$, and since $\int_s^{\tau}|\bb(w,\g(w))|dw<+\infty$ when $s>-\infty$ (and symmetrically at $t$) by Step 3, it extends to all $s',t'\in I$ by continuity of $\g$ and dominated convergence. Second, $(e_u)_\#\eeta=(e_u)_\#\tilde\eeta=\Leb{d}$ for every $u\in O$. Assume that $s>-\infty$, and let us prove that $(e_s)_\#\eeta=\Leb{d}$. The case of $t$ is symmetric. Let $\phi\in C_c(\R^d)$, let $R>0$ be such that $\supp\phi\subset B_R$, let $c_2:=\|g_2\|_{L^1(s,\tau)}$, let $L>c_2$, and let
\begin{equation*}
F_L:=\Big\{\g\in\G\lfloor_I\;:\;\int_s^{\tau}h_\g(w)\,dw\leq L\Big\}.
\end{equation*}
By \eqref{eqn_gronwall}, for $\eeta$-a.e.\ $\g\in F_L$ and every $u\in[s,\tau]$ with $\g(u)\in B_R$, we have $\g(\tau)\in B_{(1+R)e^L}$, so that, for $\eeta$-a.e.\ $\g\in\G\lfloor_I$ and every $u\in[s,\tau]$, we have
\begin{equation*}
|\phi(\g(u))|\chi_{F_L}(\g)\leq\|\phi\|_{L^\infty(\R^d)}\chi_{B_{(1+R)e^L}}(\g(\tau)),
\end{equation*}
where the right-hand side is $\eeta$-integrable since $(e_{\tau})_\#\eeta=\Leb{d}$. By dominated convergence and continuity of the curves, we get
\begin{equation*}
\int_{F_L}\phi(\g(u))\,\eeta(d\g)\longrightarrow\int_{F_L}\phi(\g(s))\,\eeta(d\g)\qquad\text{as }u\downarrow s.
\end{equation*}
On the other hand, by \eqref{eqn_b1_integrable} and Chebyshev's inequality, we have
\begin{equation*}
\eeta(\G\lfloor_I\backslash F_L)\leq\eeta\Big(\Big\{\g\in\G\lfloor_I\;:\;\int_s^{\tau}\frac{|\bb_1(w,\g(w))|}{1+|\g(w)|}\,dw>L-c_2\Big\}\Big)\leq\frac{\|g_1\|_{L^1(s,\tau)}}{L-c_2}.
\end{equation*}
Since $\int_{\G\lfloor_I}\phi(\g(u))\eeta(d\g)=\int_{\R^d}\phi(x)dx$ for every $u\in O$, we obtain
\begin{equation*}
\Big|\int_{\G\lfloor_I}\phi(\g(s))\,\eeta(d\g)-\int_{\R^d}\phi(x)\,dx\Big|\leq\frac{2\|\phi\|_{L^\infty(\R^d)}\|g_1\|_{L^1(s,\tau)}}{L-c_2},
\end{equation*}
where the left-hand side is finite by the above. Letting $L\to+\infty$, we get
\begin{equation*}
\int_{\G\lfloor_I}\phi(\g(s))\,\eeta(d\g)=\int_{\R^d}\phi(x)\,dx\qquad\text{for every }\phi\in C_c(\R^d),
\end{equation*}
so that $(e_s)_\#\eeta$ is locally finite and coincides with $\Leb{d}$ by the Riesz representation theorem.

\vspace{\baselineskip}
5. Let us prove the Markov property. Let $u\in O$, and let $A\in\mathscr{G}_I$ be a cylinder set whose times lie in $O$. Choose $n\in\N$ such that $u$ and these times lie in $I_n$, and write $A=(r^{I_n})^{-1}(A')$ for the corresponding cylinder set $A'$ in $\G\lfloor_{I_n}$. Since $(r^{I_n})_\#\eeta=(r^{I_n})_\#\tilde\eeta=\eeta^n$, and since restrictions commute with disintegrations and tensor products, we have
$$M_u(\eeta)(A)=M_u(\eeta^n)(A')=\eeta^n(A')=\eeta(A),$$
so that $M_u(\eeta)=\eeta$ by \eqref{pi_lambda}. If $u\in\{s,t\}\cap\R$, then $M_u(\eeta)=\eeta$ trivially, as in Step 3 of the proof of Theorem \ref{thm_unique_lagrang_rep}. Hence $\eeta$ is a Lagrangian representation of $(1,\bb)$ satisfying the Markov property. Finally, for every compact interval $J\subset O$ with non-empty interior, $(r^J)_\#\eeta$ is a Lagrangian representation of $(1,\bb\lfloor_J)$ satisfying the Markov property, whence $(r^J)_\#\eeta=\eeta^J$ by uniqueness.
\end{proof}

\subsection{Induction over a closed countable set}
The following induction principle replaces, for a closed countable set of singular times, the induction over consecutive singular times which is available when this set is finite.

\begin{figure}[ht]
\centering
\definecolor{indgood}{RGB}{30,120,60}
\definecolor{indbad}{RGB}{190,30,30}
\definecolor{indglue}{RGB}{30,80,170}
\def\indpos#1{3+6*0.55^(#1)}
\resizebox{\linewidth}{!}{%
\begin{tikzpicture}[x=1.1cm, y=0.88cm,
  indline/.style={thick, black!70},
  indP/.style={indgood, thick},
  indPthin/.style={indgood!70, semithick},
  indPnew/.style={indglue, very thick},
  indbadpt/.style={circle, fill=indbad, inner sep=0pt, minimum size=4.2pt},
  indgoodpt/.style={circle, draw=indgood, fill=white, thick, inner sep=0pt, minimum size=4.2pt},
  indtitle/.style={anchor=west, font=\small},
  indlab/.style={font=\scriptsize}]
\begin{scope}[yshift=0cm]
  \node[indtitle] at (-0.3,1.45) {\textbf{1.} Intervals whose interior avoids $D$ lie in $\mathscr{P}$, by (F1).};
  \draw[indline] (0,0) -- (12,0);
  \foreach \e/\l in {0/{\inf I},12/{\sup I}} \draw[indline] (\e,-0.12) -- (\e,0.12) node[pos=0, below=2pt, indlab] {$\l$};
  \draw[indP] (0,0) to[bend left=35] (3,0);
  \foreach \n in {0,...,6} {
    \pgfmathsetmacro{\a}{\indpos{\n+1}} \pgfmathsetmacro{\b}{\indpos{\n}}
    \draw[indP] (\a,0) to[bend left=40] (\b,0);
  }
  \draw[indP] (9,0) to[bend left=40] (11,0);
  \draw[indP] (11,0) to[bend left=40] (12,0);
  \foreach \n in {0,...,14} { \pgfmathsetmacro{\a}{\indpos{\n}} \node[indbadpt] at (\a,0) {}; }
  \node[indbadpt] at (11,0) {};
  \node[indbadpt] at (3,0) {};
  \node[below=3pt, indlab] at (3,0) {$u$};
\end{scope}
\begin{scope}[yshift=-2.9cm]
  \node[indtitle] at (-0.3,1.6) {\textbf{2.} Gluing by (F2): every isolated point of $D$ is good.};
  \draw[indline] (0,0) -- (12,0);
  \foreach \e in {0,12} \draw[indline] (\e,-0.12) -- (\e,0.12);
  \pgfmathsetmacro{\pa}{\indpos{0}} \pgfmathsetmacro{\pb}{\indpos{1}} \pgfmathsetmacro{\pc}{\indpos{2}}
  \draw[indPthin] (\pc,0) to[bend left=40] (\pb,0);
  \draw[indPthin] (\pb,0) to[bend left=40] (\pa,0);
  \draw[indPnew] (\pc,0) to[bend left=38] node[above, indlab] {(F2)} (\pa,0);
  \foreach \n in {0,...,14} { \pgfmathsetmacro{\a}{\indpos{\n}} \node[indgoodpt] at (\a,0) {}; }
  \node[indgoodpt] at (11,0) {};
  \node[indbadpt] at (3,0) {};
  \node[below=3pt, indlab] at (3,0) {$u$};
\end{scope}
\begin{scope}[yshift=-6.7cm]
  \node[indtitle] at (-0.3,2.75) {\textbf{3.} An isolated bad point $u$ is good, by (F3) and (F2).};
  \draw[indline] (0,0) -- (12,0);
  \foreach \e in {0,12} \draw[indline] (\e,-0.12) -- (\e,0.12);
  \pgfmathsetmacro{\t}{\indpos{1}}
  \foreach \k in {2,...,7} {
    \pgfmathsetmacro{\a}{\indpos{\k}}
    \draw[indPthin, opacity=0.75] (\a,0) to[bend left=50] (\t,0);
  }
  \draw[indPnew] (3,0) to[bend left=62] node[pos=0.88, right=2pt, indlab] {(F3)} (\t,0);
  \draw[indP] (0,0) to[bend left=50] node[pos=0.5, below=1pt, indlab, indgood] {(F1)} (3,0);
  \draw[indPnew, dashed] (0,0) to[bend left=52] node[above, indlab] {(F2)} (\t,0);
  \foreach \n in {0,...,14} { \pgfmathsetmacro{\a}{\indpos{\n}} \node[indgoodpt] at (\a,0) {}; }
  \node[indgoodpt] at (11,0) {};
  \node[indgoodpt, draw=indglue, very thick] at (3,0) {};
  \node[below=3pt, indlab] at (3,0) {$u$};
  \node[below=3pt, indlab] at (\t,0) {$t$};
  \node[below=3pt, indlab] at (0,0) {$s$};
  \node[indlab, indgood] at (5.56,0.12) {$J$};
\end{scope}
\begin{scope}[yshift=-9.5cm]
  \node[indtitle] at (-0.3,1.45) {\textbf{4.} By the Baire category theorem, no bad point remains.};
  \draw[indline] (0,0) -- (12,0);
  \foreach \e in {0,12} \draw[indline] (\e,-0.12) -- (\e,0.12);
  \draw[indP, very thick] (0,0) to[bend left=12] (12,0);
  \foreach \n in {0,...,14} { \pgfmathsetmacro{\a}{\indpos{\n}} \node[indgoodpt] at (\a,0) {}; }
  \node[indgoodpt] at (11,0) {};
  \node[indgoodpt] at (3,0) {};
\end{scope}
\end{tikzpicture}}
\caption{Sketch of the proof of Lemma \ref{lem_induction}, for a set $D$ with a single accumulation point $u$. Arcs represent intervals of $\mathscr{P}$, red dots represent points which may be bad, and circles represent good points. (1) By (F1), every closed interval whose interior avoids $D$ lies in $\mathscr{P}$. (2) By (F2), intervals of $\mathscr{P}$ with a common endpoint are glued together, so that every isolated point of $D$ is good. (3) The compact intervals $J\subset(u,t)$ lie in $\mathscr{P}$ by Step 2, so that $[u,t]\in\mathscr{P}$ by (F3). Since $[s,u]\in\mathscr{P}$, (F2) shows that $u$ is good. (4) In general, the set of bad points is closed, countable, and has no isolated point by Step 3. By the Baire category theorem, it is empty.}
\label{fig_induction}
\end{figure}
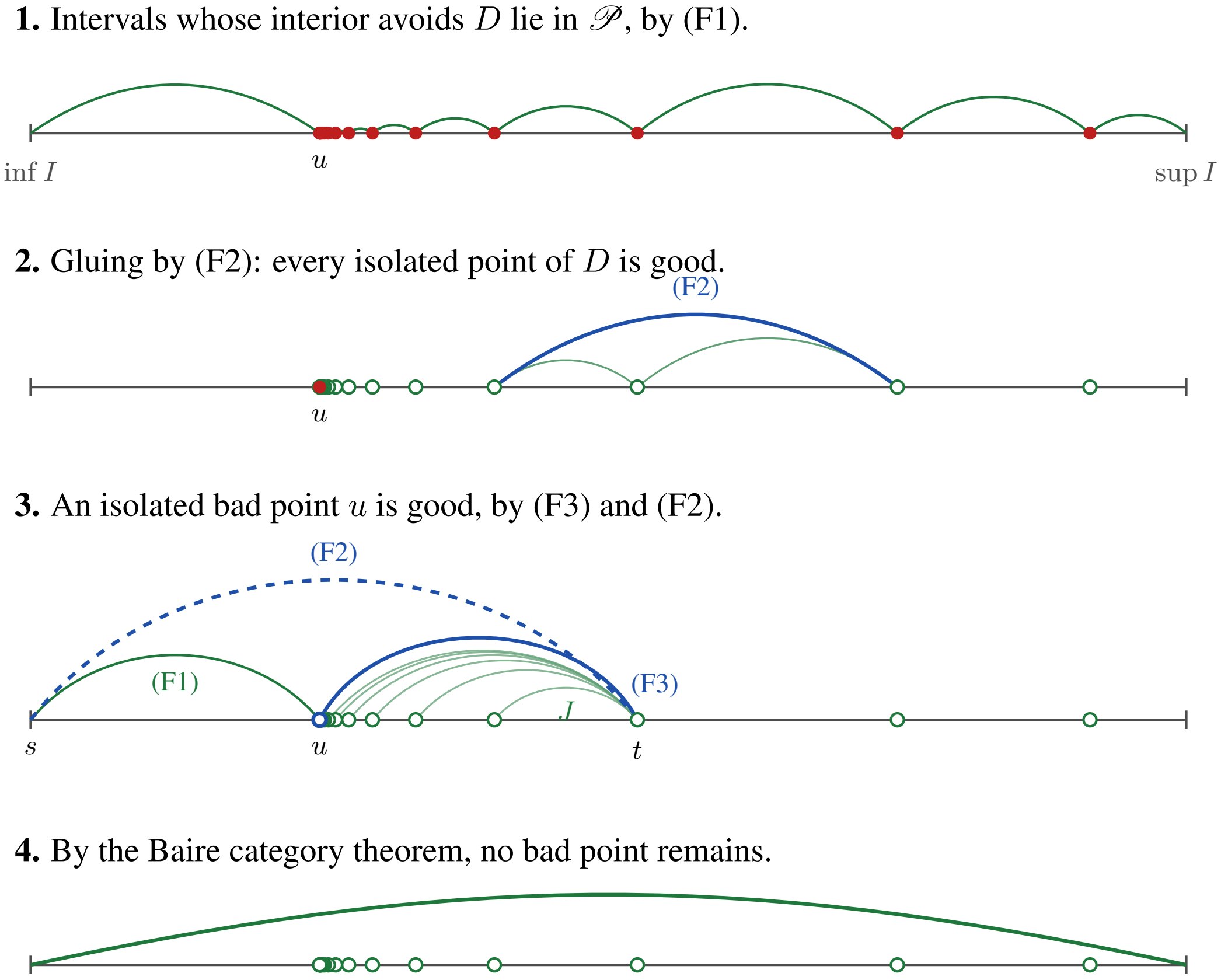

\begin{lemma}[Induction over a closed countable set]\label{lem_induction}
Let $D\subset\R$ be a closed countable set, let $I$ be a closed interval with non-empty interior, and let $\mathscr{P}$ be a family of closed subintervals of $I$ with non-empty interior. Assume that, for all $s,t\in[-\infty,+\infty]$ with $s<t$ and $[s,t]\subset I$, the following hold:
\begin{enumerate}
\item[(F1)] if $(s,t)\cap D=\emptyset$, then $[s,t]\in\mathscr{P}$;
\item[(F2)] if $u\in(s,t)$ is such that $[s,u]\in\mathscr{P}$ and $[u,t]\in\mathscr{P}$, then $[s,t]\in\mathscr{P}$;
\item[(F3)] if every compact interval $J\subset(s,t)$ with non-empty interior lies in $\mathscr{P}$, then $[s,t]\in\mathscr{P}$.
\end{enumerate}
Then every closed subinterval of $I$ with non-empty interior lies in $\mathscr{P}$.
\end{lemma}
Let us give a rough idea of the proof. Call a point of $I$ good if every compact interval with non-empty interior contained in a small enough neighbourhood of this point lies in $\mathscr{P}$, and bad otherwise. By (F1), every bad point is a point of $D$, so that the set of bad points is a closed countable set. By (F2), intervals of $\mathscr{P}$ can be glued together, so that every compact interval consisting of good points lies in $\mathscr{P}$. If a bad point were isolated among the bad points, then (F3) would show that the intervals ending at this point lie in $\mathscr{P}$, and (F2) would show that it is in fact good. Hence the set of bad points has no isolated point. Since, by the Baire category theorem, every non-empty closed countable subset of $\R$ has an isolated point, there is no bad point at all. This argument replaces a transfinite induction over the successive sets of accumulation points of $D$. In the proof below, $G$ denotes the set of good points, and $Z$ the set of bad points. Figure \ref{fig_induction} illustrates the argument on an example.

\begin{proof}
For $u\in I$ and $\delta>0$, let $U_\delta(u):=(u-\delta,u+\delta)\cap I$. Let $G$ be the set of those $u\in I$ for which there exists $\delta>0$ such that every compact interval $J\subset U_\delta(u)$ with non-empty interior lies in $\mathscr{P}$, and let $Z:=I\backslash G$.

\vspace{\baselineskip}
1. Let us prove that $Z$ is closed and that $Z\subset D$. If $u\in G$ and $\delta>0$ is as above, then every $v\in U_\delta(u)$ lies in $G$, with $\delta-|u-v|$ in place of $\delta$. Hence $G$ is relatively open in $I$, so that $Z$ is closed in $I$, hence in $\R$. If $u\in I\backslash D$, then, since $D$ is closed, there exists $\delta>0$ such that $(u-\delta,u+\delta)\cap D=\emptyset$, and every compact interval $J\subset U_\delta(u)$ with non-empty interior lies in $\mathscr{P}$ by (F1). Hence $u\in G$.

\vspace{\baselineskip}
2. Let us prove that every compact interval $J=[s',t']\subset G$ with $s'<t'$ lies in $\mathscr{P}$. For every $u\in J$, choose $\delta_u>0$ as in the definition of $G$. Let $\lambda>0$ be a Lebesgue number of the open cover $\{(u-\delta_u,u+\delta_u)\}_{u\in J}$ of the compact set $J$, and let $m\in\N$ and $s'=p_0<p_1<\dots<p_m=t'$ be such that $p_{j+1}-p_j<\lambda$ for every $j\in\{0,\dots,m-1\}$. Then, for every $j\in\{0,\dots,m-1\}$, the interval $[p_j,p_{j+1}]$ is contained in $U_{\delta_u}(u)$ for some $u\in J$, hence lies in $\mathscr{P}$, and applying (F2) $m-1$ times shows that $J\in\mathscr{P}$.

\vspace{\baselineskip}
3. Let us prove that $Z$ has no isolated point. Assume by contradiction that $u\in Z$ and $\delta>0$ satisfy $U_\delta(u)\cap Z=\{u\}$. Let $v\in U_\delta(u)$ with $v<u$. Every compact interval with non-empty interior contained in $(v,u)$ is contained in $G$, hence lies in $\mathscr{P}$ by Step 2, so that $[v,u]\in\mathscr{P}$ by (F3). Similarly, $[u,w]\in\mathscr{P}$ for every $w\in U_\delta(u)$ with $w>u$. Let now $J=[s',t']\subset U_\delta(u)$ be a compact interval with $s'<t'$. If $u\notin J$, then $J\subset G$, and $J\in\mathscr{P}$ by Step 2. If $u\in\{s',t'\}$, then $J\in\mathscr{P}$ by the above. Finally, if $s'<u<t'$, then $J\in\mathscr{P}$ by the above and (F2). Hence $u\in G$, a contradiction.

\vspace{\baselineskip}
4. Let us conclude. Assume by contradiction that $Z\neq\emptyset$. Since $Z$ is a closed subset of $\R$, it is a complete metric space, and since $Z\subset D$ is countable, it is the countable union of the closed sets $\{z\}$, $z\in Z$. By the Baire category theorem, one of these sets has non-empty interior in $Z$, i.e.\ $Z$ has an isolated point, which contradicts Step 3. Hence $Z=\emptyset$ and $G=I$, so that by Step 2, every compact subinterval of $I$ with non-empty interior lies in $\mathscr{P}$. Finally, if $s,t\in[-\infty,+\infty]$ satisfy $s<t$ and $[s,t]\subset I$, then every compact interval $J\subset(s,t)$ with non-empty interior lies in $\mathscr{P}$, so that $[s,t]\in\mathscr{P}$ by (F3).
\end{proof}

\begin{remark}\label{rem_induction_sharp}
Countability of $D$ cannot be dispensed with in Lemma \ref{lem_induction}. Indeed, for every closed set $D\subset\R$, the family of closed intervals $J\subset\R$ with non-empty interior such that $\mathring J\cap D$ is countable satisfies (F1), (F2) and (F3) with $I=\R$, and it does not contain $\R$ when $D$ is uncountable. When $D$ is finite, Lemma \ref{lem_induction} reduces to an induction over consecutive elements of $D$. For a general closed countable set $D$, its proof may be rephrased as a transfinite induction over the Cantor--Bendixson derivatives of $D$.
\end{remark}

\begin{proof}[Proof of Theorem \ref{thm_main}]
Let $\mathscr{P}$ be the family of closed intervals $J\subset\R$ with non-empty interior such that there exists a unique Lagrangian representation of $(1,\bb\lfloor_J)$ satisfying the Markov property, which we denote by $\eeta^J$. By Lemma \ref{lem_induction} with $I=\R$, it suffices to check that $\mathscr{P}$ satisfies (F1), (F2) and (F3), since then $\R\in\mathscr{P}$, which proves the theorem. Recall that $\bb$ satisfies \eqref{eqn_GH} on every closed interval, and that, if $\ssigma$ is a Lagrangian representation of $(1,\bb\lfloor_J)$ satisfying the Markov property and $J'\subset J$ is a closed interval, then $(r^{J'})_\#\ssigma$ is a Lagrangian representation of $(1,\bb\lfloor_{J'})$ satisfying the Markov property. Let $s,t\in[-\infty,+\infty]$ with $s<t$.

\vspace{\baselineskip}
(F1) Assume that $(s,t)\cap D=\emptyset$. Then every compact subset of $(s,t)$ is a compact subset of $\R\backslash D$, so that $\bb\lfloor_{[s,t]}\in L^1_{loc}((s,t);BV_{loc}(\R^d;\R^d))$, and $[s,t]\in\mathscr{P}$ by Theorem \ref{thm_unique_lagrang_rep}.

\vspace{\baselineskip}
(F2) Let $u\in(s,t)$ be such that $[s,u],[u,t]\in\mathscr{P}$, let $I_1:=[s,u]$ and $I_2:=[u,t]$, and let $\eeta$ be the unique measure given by Lemma \ref{lem_markov_unique} with $\eeta^1=\eeta^{I_1}$ and $\eeta^2=\eeta^{I_2}$. It satisfies the Markov property, and it is concentrated on integral curves of $\bb\lfloor_{[s,t]}$, since $\eeta^1$ and $\eeta^2$ are and \eqref{eqn_integral_curve} is additive with respect to the time interval. Hence it is a Lagrangian representation of $(1,\bb\lfloor_{[s,t]})$. Conversely, if $\ssigma$ is a Lagrangian representation of $(1,\bb\lfloor_{[s,t]})$ satisfying the Markov property, then $(r^{I_1})_\#\ssigma$ and $(r^{I_2})_\#\ssigma$ are Lagrangian representations of $(1,\bb\lfloor_{I_1})$ and $(1,\bb\lfloor_{I_2})$ respectively, satisfying the Markov property. By uniqueness, $(r^{I_1})_\#\ssigma=\eeta^1$ and $(r^{I_2})_\#\ssigma=\eeta^2$, and $\ssigma=\eeta$ by Lemma \ref{lem_markov_unique}. Hence $[s,t]\in\mathscr{P}$.

\vspace{\baselineskip}
(F3) Assume that every compact interval $J\subset(s,t)$ with non-empty interior lies in $\mathscr{P}$. By Lemma \ref{lem_limit}, there exists a Lagrangian representation of $(1,\bb\lfloor_{[s,t]})$ satisfying the Markov property. Let $\ssigma$ and $\ssigma'$ be two such Lagrangian representations. Let $A\in\mathscr{G}_{[s,t]}$ be a cylinder set whose times $t_1,\dots,t_n$ lie in $(s,t)$, choose $s'\in(s,\min_{i\in\{1,\dots,n\}}t_i)$ and $t'\in(\max_{i\in\{1,\dots,n\}}t_i,t)$, and write $A=(r^{[s',t']})^{-1}(A')$ for the corresponding cylinder set $A'$ in $\G\lfloor_{[s',t']}$. Since $[s',t']\in\mathscr{P}$, we have
\begin{equation*}
\ssigma(A)=(r^{[s',t']})_\#\ssigma(A')=\eeta^{[s',t']}(A')=(r^{[s',t']})_\#\ssigma'(A')=\ssigma'(A).
\end{equation*}
By \eqref{pi_lambda}, we get $\ssigma=\ssigma'$, and therefore $[s,t]\in\mathscr{P}$.
\end{proof}

\section{A non-Markovian Lagrangian representation}\label{sec_example}
In this section, we prove Theorem \ref{thm_two_non_markov}. To this end, we construct a bounded, divergence-free vector field $\bb:\R\times\R^2\to\R^2$, as well as two bounded densities $\rho^B,\rho^W:\R\times\R^2\to[0,1]$ such that $\rho^B(1,\bb)$ and $\rho^W(1,\bb)$ solve \eqref{eqn_PDE}.

\medskip
\emph{Overview.} The construction is that of De Lellis and Giri \cite{DeLellis_Giri22}, which builds on Depauw's vector field \cite{Depauw03}. Its building block is an autonomous vector field $\uu$ whose flow turns, in time $1/2$, a chessboard with squares of side $1$ into a chessboard with squares of side $1/2$. Rescaling $\uu$ in space and time, we obtain a vector field $\bb$ on $[-1,0)$ which refines the chessboard infinitely many times before time $0$. At time $-1$, the density $\rho^B$ (resp.\ $\rho^W$) is the indicator function of the black (resp.\ white) squares of the chessboard. It is then transported by $\bb$, and it converges to the uniform density $1/2$ as time increases to $0$. On $[0,1]$, we reflect $\bb$, $\rho^B$ and $\rho^W$ in time, so that both densities recover their initial chessboard at time $1$.

\medskip
\emph{The chessboard.} We call \emph{black} and \emph{white} the sets
\begin{equation*}
\mathscr{B}:=\{x\in\R^2\,:\,\lfloor x_1\rfloor+\lfloor x_2\rfloor\text{ is odd}\}\qquad\text{and}\qquad\mathscr{W}:=\R^2\backslash\mathscr{B}.
\end{equation*}
They form a chessboard pattern made of the unit squares $z+[0,1)^2$, $z\in\mathbb{Z}^2$: the square $z+[0,1)^2$ is black if $z_1+z_2$ is odd, and white if $z_1+z_2$ is even. The indicator function of the black squares is
\begin{equation*}
\chi_{\mathscr{B}}(x)=\big(\lfloor x_1\rfloor+\lfloor x_2\rfloor\big)\ \mathrm{mod}\ 2\qquad\text{for }x=(x_1,x_2)\in\R^2.
\end{equation*} For $k\in\N$, the map $x\mapsto\chi_{\mathscr{B}}(2^kx)$ is the indicator function of a finer chessboard, with squares of side $2^{-k}$, and $x\mapsto1-\chi_{\mathscr{B}}(2^kx)$ is the indicator function of the complementary chessboard.

\medskip
\emph{The building block.} Define the autonomous vector field $\vv:\R^2\to\R^2$ by setting, for $x=(x_1,x_2)\in\R^2$,
\[
\vv(x) =
\begin{cases}
(0, 4x_1), &\text{if }1/2 > |x_1| > |x_2|, \\
(-4x_2, 0), &\text{if }1/2 > |x_2| > |x_1|, \\
(0, 0), &\text{otherwise.}
\end{cases}
\]
The diagonals $\{|x_1|=|x_2|\}$ divide the square $(-1/2,1/2)^2$ into four triangles. The field $\vv$ is linear on each of them, and it vanishes outside this square. Its normal component is continuous across the diagonals and across the boundary of the square. Hence $\vv$ is a bounded, divergence-free vector field in $BV(\R^2;\R^2)$. For $r\in(0,1/2)$, the field $\vv$ is tangent to the boundary of the square $(-r,r)^2$, along which it has constant speed $4r$ in the anticlockwise direction. Since this boundary has length $8r$, every trajectory of $\vv$ in $(-1/2,1/2)^2$ covers a quarter of it in time $1/2$.

For $y\in\mathbb{Z}^2$, let $S_y:=y+[-1/2,1/2]^2$ be the unit square centred at $y$, and let
\begin{equation*}
\Lambda:=\{y\in\mathbb{Z}^2\,:\,y_1+y_2\text{ is even}\}.
\end{equation*}
We call $S_y$ a \emph{rotating} square if $y\in\Lambda$, and a \emph{fixed} square otherwise. Rotating and fixed squares alternate, like the squares of a chessboard. Periodise $\vv$ by setting
\begin{equation*}
\uu(x):=\sum_{y\in\Lambda}\vv(x-y)\qquad\text{for }x\in\R^2.
\end{equation*}
Thus $\uu$ coincides with a translate of $\vv$ on every rotating square, and it vanishes on every fixed square. It is a bounded, divergence-free vector field in $BV_{loc}(\R^2;\R^2)$. By Theorem \ref{thm_ambrosio}(2), applied to the autonomous vector field $\uu$ on every compact time interval, there exists a unique regular Lagrangian flow $\XX$ along $\uu$. By the above description of the trajectories of $\vv$, it has the following property.
\begin{itemize}
	\item[(R)] For every $t\in\R$ and $y\in\mathbb{Z}^2$, the map $\XX(t,\cdot)$ is measure preserving, and its restriction to $S_y$ is a Lipschitz bijection of $S_y$ onto itself. Moreover, $\XX(1/2,\cdot)$ is the anticlockwise rotation of angle $\pi/2$ around $y$ on every rotating square $S_y$, and the identity on every fixed square $S_y$.
\end{itemize}

\begin{figure}[ht]
\centering
\begin{tikzpicture}[scale=1.25]
\begin{scope}
	\clip (-1.5,-1.5) rectangle (1.5,1.5);
	\foreach \x in {-2,...,1} \foreach \y in {-2,...,1} {
		\pgfmathtruncatemacro{\c}{mod(\x+\y+10,2)}
		\ifnum\c=1 \fill[black!40] (\x,\y) rectangle ++(1,1); \fi
	}
	\foreach \a in {-0.5,0.5} { \draw[thick] (\a,-1.5) -- (\a,1.5); \draw[thick] (-1.5,\a) -- (1.5,\a); }
	\foreach \cx/\cy in {0/0,1/1,1/-1,-1/1,-1/-1} {
		\draw[very thin, black!55] (\cx-0.5,\cy-0.5) -- (\cx+0.5,\cy+0.5);
		\draw[very thin, black!55] (\cx-0.5,\cy+0.5) -- (\cx+0.5,\cy-0.5);
		\foreach \r in {0.17,0.34} {
			\draw[thick, ->, >=stealth] (\cx+\r,\cy-\r) -- (\cx+\r,\cy+\r);
			\draw[thick, ->, >=stealth] (\cx+\r,\cy+\r) -- (\cx-\r,\cy+\r);
			\draw[thick, ->, >=stealth] (\cx-\r,\cy+\r) -- (\cx-\r,\cy-\r);
			\draw[thick, ->, >=stealth] (\cx-\r,\cy-\r) -- (\cx+\r,\cy-\r);
		}
	}
\end{scope}
\draw[thick] (-1.5,-1.5) rectangle (1.5,1.5);
\node[below, font=\small] at (0,-1.55) {$\chi_{\mathscr{B}}$};
\draw[->, >=stealth, thick] (1.8,0) -- node[above, font=\small] {$\XX(1/2,\cdot)$} (2.9,0);
\begin{scope}[shift={(4.7,0)}]
	\begin{scope}
		\clip (-1.5,-1.5) rectangle (1.5,1.5);
		\foreach \i in {-4,...,3} \foreach \j in {-4,...,3} {
			\pgfmathtruncatemacro{\c}{mod(\i+\j+20,2)}
			\ifnum\c=0 \fill[black!40] (\i/2,\j/2) rectangle ++(0.5,0.5); \fi
		}
		\foreach \a in {-0.5,0.5} { \draw[thick] (\a,-1.5) -- (\a,1.5); \draw[thick] (-1.5,\a) -- (1.5,\a); }
	\end{scope}
	\draw[thick] (-1.5,-1.5) rectangle (1.5,1.5);
	\node[below, font=\small] at (0,-1.55) {$1-\chi_{\mathscr{B}}(2\,\cdot)$};
\end{scope}
\end{tikzpicture}
\caption{Refinement of the chessboard by the flow of $\uu$, see \eqref{e:refining}. The thick lines delimit the squares $S_y$, and the shaded regions are black. Left: the chessboard $\chi_{\mathscr{B}}$. On the five rotating squares, the arrows show the anticlockwise motion along the trajectories of $\uu$, while $\uu$ vanishes on the four fixed squares. Right: the chessboard transported by $\XX(1/2,\cdot)$. In every square $S_y$, the upper-right and lower-left quarters are now black. Adapted from \cite{DeLellis_Giri22}.}
\label{fig_refining}
\end{figure}
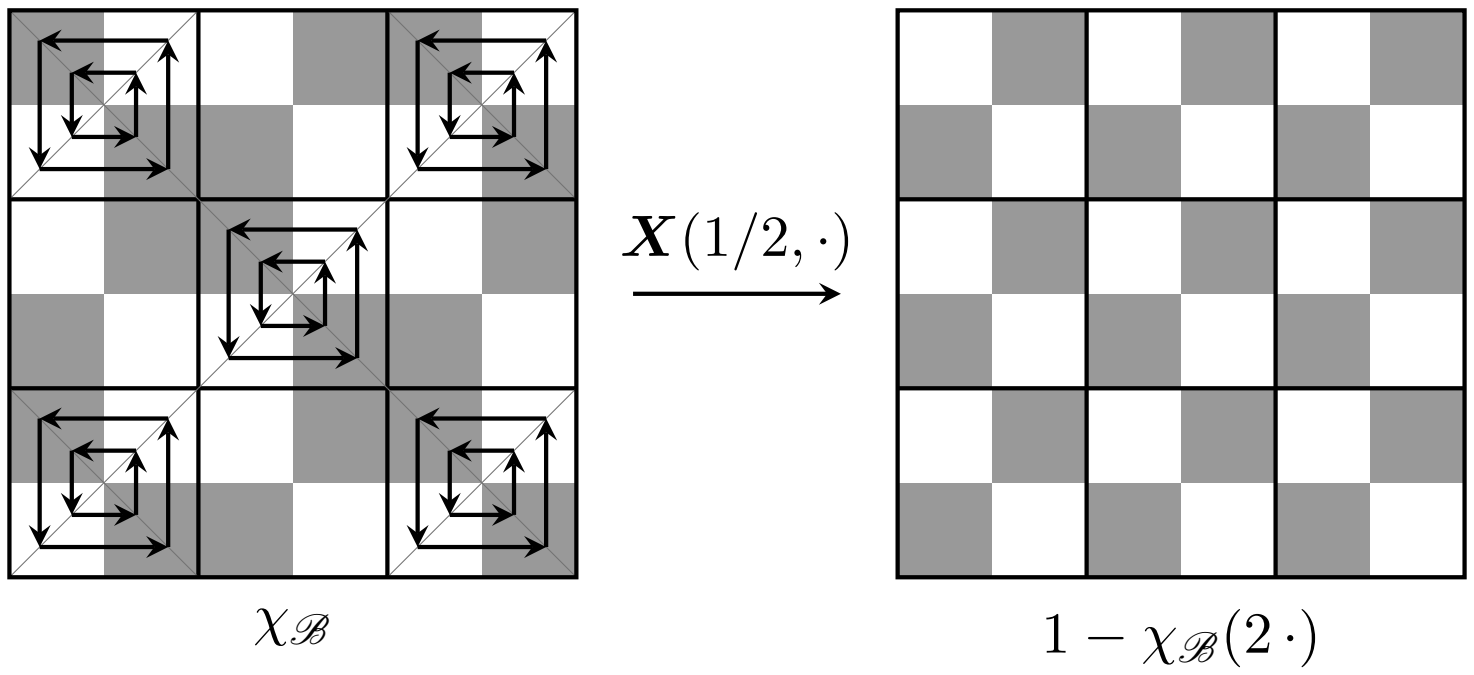

\medskip
\emph{Refinement of the chessboard.} The following property is the heart of the construction. Transporting the chessboard $\chi_{\mathscr{B}}$ by $\XX(1/2,\cdot)$ yields the complementary chessboard with squares of side $1/2$. In other words, for $\Leb{2}$-a.e.\ $x\in\R^2$, we have
\begin{equation}\label{e:refining}
\chi_{\mathscr{B}}\big(\XX(1/2,\cdot)^{-1}(x)\big)=1-\chi_{\mathscr{B}}(2x).
\end{equation}
To see this, divide each square $S_y$ into four quarters of side $1/2$, namely the upper-right quarter $y+[0,1/2]^2$, the upper-left quarter $y+[-1/2,0]\times[0,1/2]$, the lower-left quarter $y+[-1/2,0]^2$, and the lower-right quarter $y+[0,1/2]\times[-1/2,0]$. They lie in four different squares of the chessboard $\chi_{\mathscr{B}}$. The upper-right and lower-left quarters have the colour of the square $y+[0,1)^2$, which is white if $S_y$ is rotating and black if $S_y$ is fixed. The two other quarters have the other colour. Thus the colours of the four quarters alternate around $y$.
\begin{itemize}
	\item On a rotating square $S_y$, the map $\XX(1/2,\cdot)$ moves each quarter rigidly onto the next quarter in the anticlockwise order, by (R). Since consecutive quarters have different colours, this swaps the colours of all four quarters. Hence the upper-right and lower-left quarters become black, and the two others become white.
	\item On a fixed square $S_y$, nothing moves, by (R). The upper-right and lower-left quarters are already black, and the two others are white.
\end{itemize}
Therefore, after time $1/2$, the upper-right and lower-left quarters of every square $S_y$ are black, and the two others are white. These quarters are exactly the squares of the chessboard $1-\chi_{\mathscr{B}}(2\,\cdot)$, with the same colours. For instance, if $x$ lies in the interior of the upper-right quarter of $S_y$, then $\lfloor 2x_1\rfloor+\lfloor 2x_2\rfloor=2y_1+2y_2$ is even, so that $1-\chi_{\mathscr{B}}(2x)=1$. This proves \eqref{e:refining}, which is illustrated in Figure \ref{fig_refining}.

\medskip
\emph{The vector field.} We define $\bb$ by rescaling $\uu$ on the dyadic time intervals. For $x\in\R^2$, $k\in\N$ and $t\in[-2^{-k},-2^{-k-1})$, set $\bb(t,x):=\uu(2^kx)$. For $x\in\R^2$, set $\bb(t,x):=-\bb(-t,x)$ for $t\in(0,1]$, $\bb(0,x):=0$, and $\bb(t,x):=0$ for $t\in\R\backslash[-1,1]$. Note that $\bb$ is bounded by $\|\vv\|_{L^\infty}$, so that it satisfies \eqref{eqn_GH} on $\R$ with $\bb_1=0$. Moreover, $\bb\in L^1_{loc}(\R\backslash\{0\};BV_{loc}(\R^2;\R^2))$. On the other hand, we have $|D(\uu(2^k\cdot))|(K)\simeq 2^k\Leb{2}(K)$ for every $k\in\N$ and every cube $K\subset\R^2$ of side length at least $2$. Hence the integral $\int_{-1}^0|D\bb(t,\cdot)|(K)\,dt$ is infinite, so that $\bb\notin L^1_{loc}(\R;BV_{loc}(\R^2;\R^2))$.

The vector field $\bb$ is self-similar. Indeed, for every $k\in\N$, if $\g$ is a trajectory of $\uu$ on $[0,1/2]$, then $t\mapsto2^{-k}\g(2^kt+1)$ is a trajectory of $\bb$ on $[-2^{-k},-2^{-k-1}]$. Hence, for $t\in[-2^{-k},-2^{-k-1}]$, the flow of $\bb$ from time $-2^{-k}$ to time $t$ is the map $x\mapsto2^{-k}\XX(2^kt+1,2^kx)$. It is a rescaled copy of the flow of $\uu$ from time $0$ to time $2^kt+1\in[0,1/2]$.

\medskip
\emph{The densities on $[-1,0]$.} For $k\in\N$, $t\in[-2^{-k},-2^{-k-1}]$ and $x\in\R^2$, set
\begin{equation}\label{eqn_rhoB_explicit}
\rho^B_t(x):=
\begin{cases}
\chi_{\mathscr{B}}\big(\XX(2^kt+1,\cdot)^{-1}(2^kx)\big), &\text{if $k$ is even},\\
1-\chi_{\mathscr{B}}\big(\XX(2^kt+1,\cdot)^{-1}(2^kx)\big), &\text{if $k$ is odd}.
\end{cases}
\end{equation}
The time $-2^{-k-1}$ is the common endpoint of two consecutive dyadic intervals, and the two corresponding definitions agree there for $\Leb{2}$-a.e.\ $x\in\R^2$, by \eqref{e:refining} applied at the point $2^kx$. By the self-similarity of $\bb$, $\rho^B$ is the transport of the chessboard $\chi_{\mathscr{B}}$ by the flow of $\bb$ on $[-1,0)$. Since this flow is measure preserving and consists of integral curves of $\bb$, the map $\rho^B$ is weak-star continuous on $[-1,0)$, and $\rho^B(1,\bb)$ solves \eqref{eqn_PDE} on $(-1,0)\times\R^2$. By Theorem \ref{thm_ambrosio}(1), applied on $[-1,-\e]$ for every $\e\in(0,1)$, it is the unique weak solution on $[-1,-\e]$ with initial datum $\chi_{\mathscr{B}}$.

Taking $t=-2^{-k}$ in \eqref{eqn_rhoB_explicit}, we obtain, for every $k\in\N$ and $\Leb{2}$-a.e.\ $x\in\R^2$,
\begin{equation*}
\rho^B_{-2^{-k}}(x) = \chi_{\mathscr{B}} (2^{k} x) \quad\text{if $k$ is even,}\qquad \rho^B_{-2^{-k}}(x) =1- \chi_{\mathscr{B}} (2^{k} x)\quad\text{if $k$ is odd.}
\end{equation*}
Thus, at time $-2^{-k}$, the density $\rho^B$ is a chessboard with squares of side $2^{-k}$, and the flow of $\bb$ refines it by a factor $2$ between the times $-2^{-k}$ and $-2^{-k-1}$. More generally, \eqref{eqn_rhoB_explicit} shows that, for $t\in[-2^{-k},-2^{-k-1}]$, the function $\rho^B_t$ is obtained from $\rho^B_{2^kt}$ if $k$ is even, or from $1-\rho^B_{2^kt}$ if $k$ is odd, by a dilation of factor $2^{-k}$. For every $\t\in[-1,-1/2]$, the function $\rho^B_\t$ has average $1/2$ on every square $S_y$, $y\in\mathbb{Z}^2$, since $\chi_{\mathscr{B}}$ does and $\XX(\t+1,\cdot)$ is a measure-preserving bijection of $S_y$ by (R). Hence, for $t\in[-2^{-k},-2^{-k-1}]$, the function $\rho^B_t$ has average $1/2$ on every square $2^{-k}S_y$, $y\in\mathbb{Z}^2$, of side $2^{-k}$. Since $0\leq\rho^B_t\leq1$, it follows that $\rho^B_t \overset{*}{\rightharpoonup} 1/2$ as $t\uparrow 0$. We set $\rho^B_0:=1/2$, so that $\rho^B\in C([-1,0];w^*\text{-}L^\infty(\R^2))$.

\medskip
\emph{Reflection.} For $x\in\R^2$, set $\rho^B_t(x):=\rho^B_{-t}(x)$ for $t\in [0,1]$, and $\rho^B_t(x):=\chi_{\mathscr{B}}(x)$ for $t\in\R$ with $|t|\geq 1$. We also set $\rho^W_t(x):=1-\rho^B_t(x)$ for $(t,x)\in\R\times\R^2$. Thus $\rho^W$ is the transport of the white squares $\mathscr{W}$, in the same way as $\rho^B$ is the transport of the black squares $\mathscr{B}$. On $(0,1)$, the map $t\mapsto\rho^B_{-t}$ solves \eqref{eqn_PDE}, since $\bb(t,\cdot)=-\bb(-t,\cdot)$, and on $\R\backslash[-1,1]$, the density $\rho^B$ is constant in time while $\bb$ vanishes. Moreover, $\rho^B$ is weak-star continuous at the times $0$ and $\pm1$, since $\rho^B_t\overset{*}{\rightharpoonup}1/2$ as $t\to0$ from either side. A cut-off in time near these three times then shows that $\rho^B(1,\bb)$ solves \eqref{eqn_PDE} on $\R\times\R^2$, and so does $\rho^W(1,\bb)$, since $\bb$ is divergence-free. Note that we have
\begin{equation}\label{eqn_colours}
\rho^B_{\pm1}=\chi_{\mathscr{B}},\qquad \rho^W_{\pm1}=\chi_{\mathscr{W}},\qquad \rho^B_0=\rho^W_0=1/2.
\end{equation}

\begin{proof}[Proof of Theorem \ref{thm_two_non_markov}]
We construct a Lagrangian representation of $(1,\bb)$, and we show that it does not satisfy the Markov property at time $0$.

\vspace{\baselineskip}
1. Let us construct the Lagrangian representation. The densities $\rho^W$ and $\rho^B$ take values in $[0,1]$, are weak-star continuous in time, and satisfy $\div_{t,x}\big(\rho^W(1,\bb)\big)=\div_{t,x}\big(\rho^B(1,\bb)\big)=0$ in the sense of distributions on $\R\times\R^2$, while $\bb$ is bounded. Since $\bb$ satisfies \eqref{eqn_GH} on $\R$, Theorem \ref{thm_superposition}, applied on $I=\R$, gives a Lagrangian representation $\eeta^W$ of $\rho^W(1,\bb)$ and a Lagrangian representation $\eeta^B$ of $\rho^B(1,\bb)$. 
	Define the measure $\eeta:=\eeta^W+\eeta^B$. Since $\rho^W+\rho^B=1$, we have $\eeta\in\mathcal{M}_{\Leb{2}}(\G)$, and $\eeta$ is a Lagrangian representation of $(1,\bb)$.

\vspace{\baselineskip}
2. Let us compute $M_0(\eeta)$. Let $\{\eeta^W_{0,x}\}_{x\in\R^2}$ (resp.\ $\{\eeta^B_{0,x}\}_{x\in\R^2}$) be a disintegration of $\eeta^W$ (resp.\ $\eeta^B$) with respect to $e_0$ and $\rho^W_0\Leb{2}=\frac12\Leb{2}$ (resp.\ $\rho^B_0\Leb{2}=\frac12\Leb{2}$). Then $\eeta_{0,x}:=\frac12(\eeta^W_{0,x}+\eeta^B_{0,x})$ defines a disintegration of $\eeta$ with respect to $e_0$ and $\Leb{2}$, and by bilinearity of the tensor product, we have
	\begin{equation}\label{eqn_M0}
	\begin{split}
	M_0(\eeta)
	&=\frac{1}{4}\int_{\R^2}\Big[\eeta^{W,(-\infty,0]}_{0,x}\otimes_{(0,x)}\eeta^{W,[0,+\infty)}_{0,x}+\eeta^{W,(-\infty,0]}_{0,x}\otimes_{(0,x)}\eeta^{B,[0,+\infty)}_{0,x}\\
	&\qquad+\eeta^{B,(-\infty,0]}_{0,x}\otimes_{(0,x)}\eeta^{W,[0,+\infty)}_{0,x}+\eeta^{B,(-\infty,0]}_{0,x}\otimes_{(0,x)}\eeta^{B,[0,+\infty)}_{0,x}\Big]dx.
	\end{split}
	\end{equation}

\vspace{\baselineskip}
3. Let us show that $M_0(\eeta)\neq\eeta$. Consider the Borel set 
\begin{equation*}
A:=\{\g\in\G\;:\;\g(-1)\in \mathscr{W},\ \g(0)\in [0,1)^2,\ \g(1)\in\mathscr{B}\}, 
\end{equation*}
consisting of paths which are white at time $-1$ and black at time $1$. By \eqref{eqn_colours}, we have
\begin{equation*}
\begin{split}
&\eeta^W(A)\leq \eeta^W(\{\g(1)\in\mathscr{B}\})=\int_{\mathscr{B}}\rho^W_1(x)dx=0,\\
&\eeta^B(A)\leq \eeta^B(\{\g(-1)\in\mathscr{W}\})=\int_{\mathscr{W}}\rho^B_{-1}(x)dx=0,
\end{split}
\end{equation*} 
so that $\eeta(A)=0$. On the other hand, by \eqref{eqn_colours} again, $\eeta^W(\{\g(-1)\notin\mathscr{W}\})=0$ and $\eeta^B(\{\g(1)\notin\mathscr{B}\})=0$, so that for $\Leb{2}$-a.e.\ $x\in\R^2$ we have $\eeta^{W}_{0,x}(\{\g(-1)\in\mathscr{W}\})=1$ and $\eeta^{B}_{0,x}(\{\g(1)\in\mathscr{B}\})=1$. Since all four terms in the integrand of \eqref{eqn_M0} are non-negative, we obtain
\begin{equation*} 
M_0(\eeta)(A)\geq \frac14\int_{[0,1)^2}\eeta^{W,(-\infty,0]}_{0,x}(\{\g(-1)\in\mathscr{W}\})\,\eeta^{B,[0,+\infty)}_{0,x}(\{\g(1)\in\mathscr{B}\})\,dx=\frac14.
\end{equation*}
Therefore $M_0(\eeta)\neq\eeta$, and $\eeta$ does not satisfy the Markov property. 
\end{proof}

\section{Proof of Theorem \ref{thm_PDE}}\label{sec_PDE}
In this section, we prove Theorem \ref{thm_PDE}, and we show that strict convexity of the entropy cannot be dispensed with (Proposition \ref{prop_abs_value}). Throughout this section, $\bb$ and $D$ are as in Theorem \ref{thm_main}. Let us denote by $\eeta\in \mathcal{M}_{\Leb{d}}(\G)$ the unique Lagrangian representation of $(1,\bb)$ satisfying the Markov property, and let $\{\eeta_{t,x}\}_{x\in\R^d}$ be its disintegration with respect to $e_t$ and $\Leb{d}$. By Definition \ref{def_markov}, for every $t\in\R$ and $\Leb{d}$-a.e.\ $x\in\R^d$, we have
\begin{equation}\label{eqn_markov_disint}
\eeta_{t,x}=\eeta^{(-\infty,t]}_{t,x}\otimes_{(t,x)}\eeta^{[t,+\infty)}_{t,x}.
\end{equation}

\subsection{Solutions transported by a measure on paths}
Let $I$ be a closed interval, $s\in I$, $\ssigma\in \mathcal{M}_{\Leb{d}}(\G\lfloor_{I})$, and $\bar\rho\in L^\infty(\R^d)$. For every $t\in I$ with $t\geq s$, we define $\rho^\ssigma_t=\rho^{\ssigma,s}_t[\bar\rho]\in L^\infty(\R^d)$ by the requirement that for every $\phi\in L^1(\R^d)$, we have
	\begin{equation}\label{eqn_def_rho_sigma}
	\int_{\R^d}\phi(y)\rho^\ssigma_t(y)dy=\int_{\G\lfloor_I}\phi(\g(t))\bar\rho(\g(s))\ssigma(d\g).
	\end{equation}
We denote the corresponding family by
\begin{equation*}
\rho^{\ssigma,s}[\bar\rho]:=\{\rho^{\ssigma,s}_t[\bar\rho]\}_{t\in I\cap[s,+\infty)},
\end{equation*}
 and, when $s$ and $\bar\rho$ are fixed, we abbreviate it as $\rho^\ssigma=\{\rho^\ssigma_t\}_{t\in I\cap[s,+\infty)}$.

We start with elementary properties of these solutions.
\begin{lemma}\label{lem_well_defined}
	For every $t\in I$ with $t\geq s$, $\rho^\ssigma_t$ is well-defined, $\|\rho^\ssigma_t\|_{L^\infty(\R^d)}\leq\|\bar\rho\|_{L^\infty(\R^d)}$, the map $\bar\rho\mapsto\rho^{\ssigma,s}[\bar\rho]$ is linear, and $\rho^\ssigma_s=\bar\rho$. Moreover, letting $\{\ssigma_{t,y}\}_{y\in\R^d}$ be a disintegration of $\ssigma$ with respect to $e_t$ and $\Leb{d}$, we have for $\Leb{d}$-a.e.\ $y\in\R^d$ that
	\begin{equation}\label{eqn_rho_sigma_disint}
	\rho^\ssigma_t(y)=\int_{\G\lfloor_I}\bar\rho(\g(s))\ssigma_{t,y}(d\g).
	\end{equation}

\end{lemma}
\begin{proof}
Let $t\in I$ with $t\geq s$, and let $\phi\in L^1(\R^d)$. Since $(e_t)_\#\ssigma=\Leb{d}$, we have
\begin{equation*}
\begin{split}
\int_{\G\lfloor_I}|\phi(\g(t))||\bar\rho(\g(s))|\ssigma(d\g)&\leq \|\bar\rho\|_{L^\infty(\R^d)}\int_{\G\lfloor_I}|\phi(\g(t))|\ssigma(d\g)\\
&=\|\bar\rho\|_{L^\infty(\R^d)}\|\phi\|_{L^1(\R^d)}.
\end{split}
\end{equation*}
Hence the right-hand side of \eqref{eqn_def_rho_sigma} is a bounded linear functional on $L^1(\R^d)$ of norm at most $\|\bar\rho\|_{L^\infty(\R^d)}$, which by duality is represented by a unique element of $L^\infty(\R^d)$. Disintegrating $\ssigma$ with respect to $e_t$ in the right-hand side of \eqref{eqn_def_rho_sigma}, we obtain
\begin{equation*}
\int_{\R^d}\phi(y)\rho^\ssigma_t(y)\,dy=\int_{\R^d}\phi(y)\int_{\G\lfloor_I}\bar\rho(\g(s))\ssigma_{t,y}(d\g)\,dy\qquad\text{for every }\phi\in L^1(\R^d),
\end{equation*}
whence \eqref{eqn_rho_sigma_disint}. Linearity is clear, and $\rho^\ssigma_s=\bar\rho$ follows from \eqref{eqn_rho_sigma_disint} with $t=s$, since for every $y\in\R^d$, we have $\g(s)=y$ for $\ssigma_{s,y}$-a.e.\ $\g\in\G\lfloor_I$.
\end{proof}

The next lemma shows that every measure on paths which is concentrated on integral curves of $\bb$, whether or not it satisfies the Markov property, transports bounded initial data into weak solutions, without increasing their entropies. It provides the existence part of Theorem \ref{thm_PDE}.
\begin{lemma}\label{lem_ineq}
	Let $ I$ be a closed interval, $s\in I$, and let $\ssigma\in \mathcal{M}_{\Leb{d}}(\G\lfloor_I)$ be concentrated on integral curves of $\bb$. Then for every $t\in I$ with $t\geq s$ and every entropy $\beta$, we have
	\begin{equation}\label{eqn_contraction}
	\int_{\R^d}\beta(\rho^\ssigma_t(y))\,dy\leq \int_{\R^d}\beta(\bar\rho(x))\,dx,
	\end{equation}
	and $\rho^\ssigma$ is a weak solution on $I\cap [s,+\infty)$ with initial datum $\bar\rho$ in the sense of Definition \ref{def_weak_sol}.
\end{lemma}
\begin{proof}

\vspace{\baselineskip}
	1. Let us prove the entropy bound \eqref{eqn_contraction}. Let $\beta$ be an entropy. Let $t\in I$ with $t\geq s$, and let $\ppi:=(e_s,e_t)_\#\ssigma$, whose marginals are both $\Leb{d}$, and let $\{\ppi_y\}_{y\in \R^d}$ be a disintegration of $\ppi$ with respect to the second projection and $\Leb{d}$. By \eqref{eqn_rho_sigma_disint}, for $\Leb{d}$-a.e.\ $y\in \R^d$, we have
	\begin{equation*}
	\rho^\ssigma_t(y)=\int_{\R^d}\bar\rho(x)\ppi_y(dx).
	\end{equation*}
	Since each $\ppi_y$ is a probability measure and $\bar\rho$ is bounded, Jensen's inequality and Tonelli's theorem imply that
	\begin{equation*}
	\int_{\R^d}\beta(\rho^\ssigma_t(y))\,dy\leq \int_{\R^d}\int_{\R^d}\beta(\bar\rho(x))\,\ppi_y(dx)\,dy=\int_{\R^d}\beta(\bar\rho(x))\,dx,
	\end{equation*}
	where the last equality holds because the first marginal of $\ppi$ is $\Leb{d}$.

\vspace{\baselineskip}
2. Let us prove that $\rho^\ssigma$ solves \eqref{eqn_PDE}. Let $J$ denote the interior of $I\cap[s,+\infty)$, and let $\phi\in C^\infty_c(J\times\R^d)$. For $\ssigma$-a.e.\ $\g\in \G\lfloor_I$, the map $I\ni t\longmapsto\phi(t,\g(t))\in\R$ is absolutely continuous by \eqref{eqn_integral_curve}, and by the chain rule, for $\Leb{1}$-a.e.\ $t\in I$, we have
\begin{equation*}
\frac{d}{dt}\phi(t,\g(t))=(\partial_t\phi+\bb\cdot \nabla_x\phi)(t,\g(t)).
\end{equation*}
Now, observe that we have
\begin{equation*}
\begin{split}
&\int_{\G\lfloor_I}\int_{J}|(\partial_t\phi +\bb\cdot \nabla_x\phi)(t,\g(t))| |\bar\rho(\g(s))|dt\,\ssigma(d\g)\\
&\qquad\leq \|\bar\rho\|_{L^\infty(\R^d)}\int_{\supp\phi}\big(\|\partial_t\phi\|_{L^\infty}+\|\nabla_x\phi\|_{L^\infty}|\bb(t,x)|\big)dxdt<+\infty,
\end{split}
\end{equation*}
where we have used Fubini's theorem, $(e_t)_\#\ssigma=\Leb{d}$, and $\bb\in L^1_{loc}(\R\times\R^d;\R^d)$, which follows from \eqref{eqn_GH}. Therefore, by \eqref{eqn_def_rho_sigma} and Fubini's theorem, we obtain
\begin{equation*}
\begin{split}
&\int_{J}\int_{\R^d}\rho^\ssigma_t(x)(\partial_t\phi(t,x)+\bb(t,x)\cdot \nabla_x\phi(t,x))dxdt\\
&=\int_{J}\int_{\G\lfloor_I}\bar\rho(\g(s))(\partial_t \phi+\bb\cdot \nabla_x\phi)(t,\g(t))\ssigma(d\g)dt\\
&=\int_{\G\lfloor_I}\bar\rho(\g(s))\int_{J} \frac{d}{dt}\phi(t,\g(t))dt\,\ssigma(d\g)=0,
\end{split}
\end{equation*}
since, for $\ssigma$-a.e.\ $\g\in\G\lfloor_I$, the map $J\ni t\mapsto\phi(t,\g(t))$ has compact support in $J$.

\vspace{\baselineskip}
3. Let us prove weak-star continuity. Let $(t_n)_{n\in\N}$ be a sequence in $I\cap[s,+\infty)$ converging to some $t\in I\cap[s,+\infty)$, and let $\phi\in C_c(\R^d)$. For every $\g\in\G\lfloor_I$, we have $\phi(\g(t_n))\to\phi(\g(t))$ by continuity of $\g$, and since $(e_{t_n})_\#\ssigma=(e_t)_\#\ssigma=\Leb{d}$, we have
\begin{equation*}
\int_{\G\lfloor_I}|\phi(\g(t_n))|\,\ssigma(d\g)=\|\phi\|_{L^1(\R^d)}=\int_{\G\lfloor_I}|\phi(\g(t))|\,\ssigma(d\g).
\end{equation*}
By Scheff\'e's lemma, $\phi\circ e_{t_n}\to\phi\circ e_t$ in $L^1(\ssigma)$, and therefore, by \eqref{eqn_def_rho_sigma}, we have
\begin{equation*}
\begin{split}
\Big|\int_{\R^d}\phi(x)\big(\rho^\ssigma_{t_n}(x)-\rho^\ssigma_t(x)\big)\,dx\Big|&\leq\|\bar\rho\|_{L^\infty(\R^d)}\int_{\G\lfloor_I}|\phi(\g(t_n))-\phi(\g(t))|\,\ssigma(d\g)\\
&\longrightarrow0\qquad\text{as }n\to+\infty.
\end{split}
\end{equation*}
Since $\|\rho^\ssigma_\t\|_{L^\infty}\leq \|\bar\rho\|_{L^\infty}$ for every $\t\in I\cap[s,+\infty)$ and $C_c(\R^d)$ is dense in $L^1(\R^d)$, the convergence holds for every $\phi\in L^1(\R^d)$. By the same bound, Section \ref{sec_notation} shows that $\rho^\ssigma$ defines an element of $L^\infty((I\cap[s,+\infty))\times\R^d)$. Together with Lemma \ref{lem_well_defined}, this proves that $\rho^\ssigma$ is a weak solution with initial datum $\bar\rho$.
 \end{proof}

The Markov property enters the proof of Theorem \ref{thm_PDE} through the following lemma, which shows that the solutions transported by $\eeta$ can be restarted at any intermediate time, and are $\beta$-monotone for every entropy $\beta$.
\begin{lemma}\label{lem_monotone}
	Let $s,t,u\in\R$ with $s\leq t\leq u,$ let $\bar\rho\in L^\infty(\R^d)$, and $\rho:=\rho^{\eeta,s}[\bar\rho]$. Then we have
	\begin{equation}\label{eqn_propagation}
	\rho^{\eeta,s}_u[\bar\rho]=\rho^{\eeta,t}_u[\rho_t],
	\end{equation}
	and furthermore $\rho$ is a $\beta$-monotone solution on $[s,+\infty)$ for every entropy $\beta$ with $\int_{\R^d}\beta(\bar\rho(x))dx<+\infty$.
\end{lemma}
\begin{proof}
	Let $\phi\in L^1(\R^d)$. Notice that the function $\bar\rho\circ e_s$ only depends on $r^{(-\infty,t]}\g$, whilst the function $\phi\circ e_u$ only depends on $r^{[t,+\infty)}\g$. Therefore, using \eqref{eqn_markov_disint}, we have
	\begin{equation*}
	\begin{split}
	\int_{\R^d}\phi(x)\rho_u(x)dx
	&=\int_{\G}\phi(\g(u))\bar\rho(\g(s))\eeta(d\g)\\
	&=\int_{\R^d}\int_{\G}\phi(\g(u))\bar\rho(\g(s))\eeta_{t,x}(d\g)dx\\
			&=\int_{\R^d}\int_{\G}\phi(\g(u))\bar\rho(\g(s))(\eeta^{(-\infty,t]}_{t,x}\otimes_{(t,x)}\eeta^{[t,+\infty)}_{t,x})(d\g)dx\\
	&=\int_{\R^d}\Big(\int_{\G\lfloor_{(-\infty,t]}}\bar\rho(\g(s))\eeta_{t,x}^{(-\infty,t]}(d\g)\Big)\\
	&\qquad\times\Big(\int_{\G\lfloor_{[t,+\infty)}}\phi(\g(u))\eeta_{t,x}^{[t,+\infty)}(d\g)\Big)dx\\
&	=\int_{\R^d}\rho_t(x)\int_{\G}\phi(\g(u))\eeta_{t,x}(d\g)dx\\
&	=\int_{\R^d}\phi(y)\rho^{\eeta,t}_u[\rho_t](y)dy,
	\end{split}
	\end{equation*}
	where we used that, by \eqref{eqn_rho_sigma_disint}, for $\Leb{d}$-a.e.\ $x\in \R^d$, we have $$\int_{\G\lfloor_{(-\infty,t]}}\bar\rho(\g(s))\eeta_{t,x}^{(-\infty,t]}(d\g)=\int_{\G}\bar\rho(\g(s))\eeta_{t,x}(d\g)=\rho_t(x).$$
	This proves \eqref{eqn_propagation}. By Lemma \ref{lem_well_defined}, $\rho_t\in L^\infty(\R^d)$, and applying \eqref{eqn_contraction} with initial datum $\rho_t$ at time $t$, we get for every entropy $\beta$ that $$\int_{\R^d}\beta(\rho_u(x))\,dx\leq \int_{\R^d}\beta(\rho_t(x))\,dx,$$ where the right-hand side is finite whenever $\int_{\R^d}\beta(\bar\rho(x))dx<+\infty$, by \eqref{eqn_contraction} again.
	Since $\rho$ is a weak solution by Lemma \ref{lem_ineq}, this proves the lemma.
\end{proof}

\subsection{Entropies}
We first record a lower semicontinuity property of entropies.
\begin{lemma}\label{lem_lsc}
Let $\beta$ be an entropy, let $A\subset\R^d$ be a Borel set, and let $(f_n)_{n\in\N}$ be a sequence converging weakly-star in $L^\infty(\R^d)$ to some $f\in L^\infty(\R^d)$. Then we have
\begin{equation*}
\int_A\beta(f(x))\,dx\leq\liminf_{n\to+\infty}\int_A\beta(f_n(x))\,dx.
\end{equation*}
\end{lemma}
\begin{proof}
By the uniform boundedness principle, $M:=\sup_{n\in\N}\|f_n\|_{L^\infty(\R^d)}$ is finite, and $\|f\|_{L^\infty(\R^d)}\leq M$. Assume first that $\Leb{d}(A)<+\infty$. Then $(f_n)_{n\in\N}$ converges to $f$ weakly in $L^1(A)$, since $g\chi_A\in L^1(\R^d)$ for every $g\in L^\infty(A)$. The set $K:=\{g\in L^1(A)\,:\,|g|\leq M\text{ $\Leb{d}$-a.e.\ on }A\}$ is convex and closed in $L^1(A)$, and the functional $F(g):=\int_A\beta(g(x))dx$ is convex on $K$. It is also continuous on $K$ for the strong topology of $L^1(A)$: if $g_k\to g$ in $L^1(A)$ with $g_k\in K$ for every $k\in\N$, every subsequence has a further subsequence converging $\Leb{d}$-a.e.\ on $A$, along which $F(g_k)\to F(g)$ by dominated convergence, since $\beta$ is continuous and bounded on $[-M,M]$. Hence, for every $\lambda\in\R$, the set $\{g\in K\,:\,F(g)\leq\lambda\}$ is convex and strongly closed, thus weakly closed by Mazur's lemma, and $F$ is weakly lower semicontinuous on $K$, which proves the claim. In general, for every $R>0$, since $\beta\geq0$, we have by the above that
\begin{equation*}
\int_{A\cap B_R}\beta(f(x))\,dx\leq\liminf_{n\to+\infty}\int_{A\cap B_R}\beta(f_n(x))\,dx\leq\liminf_{n\to+\infty}\int_{A}\beta(f_n(x))\,dx,
\end{equation*}
and letting $R\to+\infty$ gives the claim by monotone convergence.
\end{proof}

The next lemma provides, for every strictly convex entropy $\beta$, a convex function measuring the distance between two functions with finite $\beta$-entropy.
\begin{lemma}\label{lem_comparison}
Let $\beta$ be a strictly convex entropy. There exists an even entropy $\psi$ such that $\psi(r)>0$ for every $r\in\R\backslash\{0\}$, and
\begin{equation}
\psi(r_1-r_2)\leq\frac12\big(\beta(r_1)+\beta(r_2)\big)\qquad\text{for all }r_1,r_2\in\R.
\end{equation}
\end{lemma}
\begin{proof}
Since $\beta$ is strictly convex and $\beta(0)=0$, we have $\beta(r)>2\beta(r/2)\geq0$ for every $r\in\R\backslash\{0\}$. For $r\in(0,+\infty)$, set
\begin{equation*}
g(r):=\min\{\beta(r),\beta(-r)\}\qquad\text{and}\qquad q(r):=\frac{g(r)}{r}.
\end{equation*}
By convexity and since $\beta(0)=0$, the maps $(0,+\infty)\ni r\mapsto\beta(r)/r$ and $(0,+\infty)\ni r\mapsto\beta(-r)/r$ are non-decreasing. Hence $q$ is non-decreasing, and $q(r)>0$ for every $r\in(0,+\infty)$. Define $\psi:\R\to[0,+\infty)$ by
\begin{equation*}
\psi(r):=\frac12\int_0^{|r|}q\Big(\frac{s}{2}\Big)ds\qquad\text{for }r\in\R.
\end{equation*}
Then $\psi$ is even, $\psi(0)=0$, and $\psi(r)>0$ for every $r\in\R\backslash\{0\}$. Its restriction to $[0,+\infty)$ is the integral of the non-negative, non-decreasing function $r\mapsto\frac12q(r/2)$, and is therefore convex and non-decreasing. Since $\psi(r)=\psi(|r|)$ for every $r\in\R$, $\psi$ is convex on $\R$. Moreover, since $q$ is non-decreasing, we have for every $r\in(0,+\infty)$ that
\begin{equation*}
\psi(2r)=\int_0^{r}q(s)\,ds\leq rq(r)=g(r),
\end{equation*}
so that $\psi(2r)=\psi(2|r|)\leq g(|r|)\leq\beta(r)$ for every $r\in\R\backslash\{0\}$. This inequality also holds for $r=0$, since $\psi(0)=\beta(0)=0$. Therefore, for all $r_1,r_2\in\R$, convexity and evenness of $\psi$ give
\begin{equation*}
\psi(r_1-r_2)=\psi\Big(\frac{2r_1+(-2r_2)}{2}\Big)\leq\frac12\psi(2r_1)+\frac12\psi(2r_2)\leq\frac12\big(\beta(r_1)+\beta(r_2)\big).
\end{equation*}
\end{proof}

For $\beta(r)=|r|^p$ with $p\in(1,+\infty)$, we may instead take $\psi=2^{-p}\beta$ in Lemma \ref{lem_comparison}, since $|r_1-r_2|^p\leq2^{p-1}(|r_1|^p+|r_2|^p)$ for all $r_1,r_2\in\R$.

The following lemma is the key consequence of monotonicity for a strictly convex entropy: it forbids oscillations from appearing right after any given time. Its proof relies on the classical fact that weak convergence, together with convergence of the integrals of a strictly convex function, implies strong convergence, see Visintin \cite{Visintin84}.
\begin{lemma}\label{lem_right_continuity}
Let $\beta$ be a strictly convex entropy, let $I$ be a closed interval, let $\rho$ be a $\beta$-monotone solution on $I$, and let $u\in I$ be such that $I\cap(u,+\infty)\neq\emptyset$. Then the following hold.
\begin{enumerate}
\item For every Borel set $A\subset\R^d$, we have $\int_A\beta(\rho_v(x))dx\to\int_A\beta(\rho_u(x))dx$ as $v\downarrow u$.
\item For every $\e>0$, there exist $R>0$ and $\delta>0$ such that
\begin{equation*}
\int_{\R^d\backslash B_R}\beta(\rho_v(x))\,dx\leq\e\qquad\text{for every }v\in[u,u+\delta]\cap I.
\end{equation*}
\item For every $R>0$, we have $\rho_v\to\rho_u$ in $L^1(B_R)$ as $v\downarrow u$.
\end{enumerate}
\end{lemma}
\begin{proof}
Let $M:=\|\rho\|_{L^\infty(I\times\R^d)}$. By weak-star continuity and weak-star lower semicontinuity of the norm, we have $\|\rho_v\|_{L^\infty(\R^d)}\leq M$ for every $v\in I$. It suffices to prove the claims along every sequence $(v_n)_{n\in\N}$ in $I\cap(u,+\infty)$ with $v_n\downarrow u$, which we fix.

\vspace{\baselineskip}
1. Let $A\subset\R^d$ be a Borel set, and let $A^c:=\R^d\backslash A$. By $\beta$-monotonicity, we have $\int_{\R^d}\beta(\rho_{v_n})\leq\int_{\R^d}\beta(\rho_u)<+\infty$ for every $n\in\N$. Since $\rho_{v_n}\to\rho_u$ weakly-star in $L^\infty(\R^d)$, Lemma \ref{lem_lsc} applied on $A^c$ gives
\begin{equation*}
\begin{split}
\limsup_{n\to+\infty}\int_A\beta(\rho_{v_n}(x))\,dx&\leq\int_{\R^d}\beta(\rho_u(x))\,dx-\liminf_{n\to+\infty}\int_{A^c}\beta(\rho_{v_n}(x))\,dx\\
&\leq\int_{A}\beta(\rho_u(x))\,dx,
\end{split}
\end{equation*}
while Lemma \ref{lem_lsc} applied on $A$ gives $\int_A\beta(\rho_u)\leq\liminf_{n\to+\infty}\int_A\beta(\rho_{v_n})$. This proves (1).

\vspace{\baselineskip}
2. Let $\e>0$. Since $\int_{\R^d}\beta(\rho_u)<+\infty$, there exists $R>0$ such that $\int_{\R^d\backslash B_R}\beta(\rho_u)\leq\e/2$, and by (1) with $A=\R^d\backslash B_R$, there exists $\delta>0$ such that $\int_{\R^d\backslash B_R}\beta(\rho_v)\leq\e$ for every $v\in[u,u+\delta]\cap I$. This proves (2).

\vspace{\baselineskip}
3. If $M=0$, there is nothing to prove. Assume that $M>0$, and let $R>0$ and $\delta\in(0,2M]$. Since $\beta$ is continuous and strictly convex, and since the set $\{(r_1,r_2)\in[-M,M]^2\,:\,|r_1-r_2|\geq\delta\}$ is compact and non-empty, the quantity
\begin{equation*}
c_\delta:=\min\Big\{\beta(r_1)+\beta(r_2)-2\beta\Big(\frac{r_1+r_2}{2}\Big)\;:\;r_1,r_2\in[-M,M],\ |r_1-r_2|\geq\delta\Big\}
\end{equation*}
is positive. Let $m_n:=(\rho_{v_n}+\rho_u)/2$ for $n\in\N$, which converges weakly-star in $L^\infty(\R^d)$ to $\rho_u$. Since the integrand below is non-negative by convexity of $\beta$, we have for every $n\in\N$ that
\begin{equation*}
\begin{split}
&c_\delta\,\Leb{d}\big(\{x\in B_R\,:\,|\rho_{v_n}(x)-\rho_u(x)|\geq\delta\}\big)\\
&\qquad\leq\int_{B_R}\Big(\beta(\rho_{v_n}(x))+\beta(\rho_u(x))-2\beta(m_n(x))\Big)dx.
\end{split}
\end{equation*}
By (1) with $A=B_R$, and by Lemma \ref{lem_lsc} applied to $(m_n)_{n\in\N}$ on $B_R$, the limit superior of the right-hand side as $n\to+\infty$ is non-positive. Since $|\rho_{v_n}-\rho_u|\leq2M$ $\Leb{d}$-a.e., we obtain
\begin{equation*}
\begin{split}
&\limsup_{n\to+\infty}\|\rho_{v_n}-\rho_u\|_{L^1(B_R)}\\
&\qquad\leq\delta\,\Leb{d}(B_R)+2M\limsup_{n\to+\infty}\Leb{d}\big(\{x\in B_R\,:\,|\rho_{v_n}(x)-\rho_u(x)|\geq\delta\}\big)\\
&\qquad=\delta\,\Leb{d}(B_R),
\end{split}
\end{equation*}
and letting $\delta\downarrow0$ proves (3).
\end{proof}

	\subsection{Flow maps on intervals free of singular times}
	Let $a\in\R$ and $c\in(a,+\infty]$ be such that $(a,c)\cap D=\emptyset,$ and set $\eeta^{[a,c]}:=(r^{[a,c]})_\#\eeta$. In view of Theorem \ref{thm_unique_lagrang_rep}, $\eeta^{[a,c]}$ is the unique Lagrangian representation of $(1,\bb\lfloor_{[a,c]})$, and for every $\t\in (a,c)$, there exists a Borel family $\{\g_{\t,y}\}_{y\in\R^d}\subset \G\lfloor_{[a,c]}$ such that $\{\ddelta_{\g_{\t,y}}\}_{y\in\R^d}$ is a disintegration of $\eeta^{[a,c]}$ with respect to $e_\t$ and $\Leb{d}$. We fix such a family for every $\t\in(a,c)$. For $\theta\in [a,c]$ and $\t\in (a,c)$, we let
	\begin{equation*}
	S_{\theta,\t}(y):=\g_{\t,y}(\theta),
	\end{equation*}
	which is the position at time $\theta$ of the curve passing through $y$ at time $\t$. Then we have
	$$(S_{\theta,\t})_\#\Leb{d}=(e_\theta)_\#\eeta^{[a,c]}=\Leb{d},$$
	i.e.\ $S_{\theta,\t}$ is measure preserving. In particular, preimages of $\Leb{d}$-negligible subsets of $\R^d$ under $S_{\theta,\t}$ are $\Leb{d}$-negligible, so that composing a map defined $\Leb{d}$-a.e.\ on $\R^d$ with $S_{\theta,\t}$ gives a map defined $\Leb{d}$-a.e.\ on $\R^d$.

The next lemma is a cocycle property of the curves $\g_{\t,y}$, which expresses that, away from singular times, they form a flow.
	\begin{lemma}
		Let $\t,\t'\in (a,c)$. Then we have
		\begin{equation}\label{eqn_curve_cocycle}
		\g_{\t',y}=\g_{\t,S_{\t,\t'}(y)} \qquad\qquad\text{for $\Leb{d}$-a.e.\ $y\in \R^d$}.
		\end{equation}
	\end{lemma}
	\begin{proof}

\vspace{\baselineskip}
		1. Let us show that each curve passes through its label. By definition of a disintegration with respect to $e_\t$, for every $y\in\R^d$, the probability measure $\ddelta_{\g_{\t,y}}$ is concentrated on $\{\g\in\G\lfloor_{[a,c]}\,:\,\g(\t)=y\}$, that is, we have
		\begin{equation}\label{eqn_label}
		\g_{\t,y}(\t)=y\qquad\text{for every }y\in\R^d,
		\end{equation}
		and similarly with $\t'$ in place of $\t$.

\vspace{\baselineskip}
		2. Let us show that $\eeta^{[a,c]}$-a.e.\ curve $\g\in\G\lfloor_{[a,c]}$ is recovered from its position at time $\t.$ Consider the set
		\begin{equation*}
		G_\t:=\{\g\in \G\lfloor_{[a,c]}\;:\;\g=\g_{\t,\g(\t)}\}.
		\end{equation*}
		The map $f_\t:\g\longmapsto (\g,\g_{\t,\g(\t)})$ is Borel, being built from the continuous map $e_\t$ and the Borel map $\R^d\ni y\mapsto\g_{\t,y}\in\G\lfloor_{[a,c]}$. Since $G_\t$ is the preimage under $f_\t$ of the diagonal of $\G\lfloor_{[a,c]}\times \G\lfloor_{[a,c]}$, which is closed because $\G\lfloor_{[a,c]}$ is a metric space, $G_\t$ is a Borel set. Since we have
		\begin{equation*}
		\eeta^{[a,c]}=\int_{\R^d}\ddelta_{\g_{\t,y}} dy,
		\end{equation*}
		we have
		\begin{equation*}
		\begin{split}
		\eeta^{[a,c]}(\G\lfloor_{[a,c]}\backslash G_\t)
		&=\Leb{d}(\{y\in\R^d\;:\;\g_{\t,y}\notin G_\t\})\\
		&=\Leb{d}(\{y\in\R^d\;:\;\g_{\t,y}\neq \g_{\t,\g_{\t,y}(\t)}\})=0,
		\end{split}
		\end{equation*}
		where the last equality follows from \eqref{eqn_label}. Thus $\g=\g_{\t,\g(\t)}$ for $\eeta^{[a,c]}$-a.e.\ $\g\in\G\lfloor_{[a,c]}$.

\vspace{\baselineskip}
		3. Let us show that for $\Leb{d}$-a.e.\ $y\in\R^d$, the curve $\g_{\t',y}$ lies in $G_\t$. Disintegrating instead at time $\t'$, we have $$\eeta^{[a,c]}=\int_{\R^d}\ddelta_{\g_{\t',y}}dy,$$
		so that, by Step 2, we obtain
		\begin{equation*}
		0=\eeta^{[a,c]}(\G\lfloor_{[a,c]} \backslash G_\t)
		=\int_{\R^d} \ddelta_{\g_{\t',y}}(\G\lfloor_{[a,c]} \backslash G_\t)dy
		=\Leb{d}(\{y\in\R^d\;:\;\g_{\t',y}\notin G_\t\}).
		\end{equation*}
		Therefore, for $\Leb{d}$-a.e.\ $y\in\R^d$, we have
		\begin{equation*}
		\g_{\t',y}=\g_{\t,\g_{\t',y}(\t)}=\g_{\t,S_{\t,\t'}(y)},
		\end{equation*}
		which proves the lemma.
	\end{proof}
In other words, for $\eeta^{[a,c]}$-a.e.\ curve $\g\in\G\lfloor_{[a,c]}$, labelling it by its position at time $\t'$ or by its position at time $\t$ gives the same curve, and $S_{\t,\t'}$ converts one label into the other. Evaluating \eqref{eqn_curve_cocycle} at time $\theta$, we obtain for all $\theta\in [a,c]$ and $\t,\t'\in(a,c)$ that
\begin{equation}
S_{\theta,\t'}(y)=S_{\theta,\t}\big(S_{\t,\t'}(y)\big) \qquad \text{for $\Leb{d}$-a.e.\ $y\in\R^d$}.
\end{equation}
Finally, for $\theta\in [a,c]$, $\t\in (a,c)$ with $\theta\leq \t$, and $\bar\rho \in L^\infty(\R^d)$, we have by \eqref{eqn_rho_sigma_disint} that
\begin{equation}\label{eqn_composition}
\rho^{\eeta^{[a,c]},\theta}_\t[\bar\rho](y)=\int\bar\rho(\g(\theta))\ddelta_{\g_{\t,y}}(d\g)=\bar\rho(S_{\theta,\t}(y))\qquad\text{for $\Leb{d}$-a.e.\ $y\in\R^d$.}
\end{equation}
We stress that $S_{\theta,\t}$ need not be injective when $\theta$ is a singular time. This is why we use the composition $\bar\rho\circ S_{\theta,\t}$ rather than a push-forward.

The following lemma shows that, on an interval free of singular times, every weak solution is transported by the maps $S_{\theta,\t}$, and therefore conserves all its entropies. This is where uniqueness away from singular times enters the proof of Theorem \ref{thm_PDE}.
\begin{lemma}\label{lem_interval_unique}
	Let $a\in\R$ and $c\in(a,+\infty]$ with $(a,c)\cap D=\emptyset$. Then the following hold.
	\begin{enumerate}
	\item Every weak solution $\rho$ on $[a,c]$ satisfies $\rho_{\t'}=\rho_\t\circ S_{\t,\t'}$ for all $\t,\t'\in(a,c)$ with $\t\leq\t'$.
	\item For every $\bar\rho\in L^\infty(\R^d)$, the map $\rho^\star:=\rho^{\eeta^{[a,c]},a}[\bar\rho]$ is a weak solution on $[a,c]$ with initial datum $\bar\rho$, which satisfies, for every $\t\in(a,c)$,
	\begin{equation}\label{eqn_char_interval}
	\rho^\star_\t(x)=\bar\rho(S_{a,\t}(x)) \qquad\text{for $\Leb{d}$-a.e.\ $x\in\R^d$}.
	\end{equation}
	In particular, for every entropy $\beta$ and every $\t\in[a,c)$, we have
	\begin{equation*}
	\int_{\R^d}\beta(\rho^\star_\t(x))\,dx=\int_{\R^d}\beta(\bar\rho(x))\,dx,
	\end{equation*}
	and $\rho^\star$ is $\beta$-monotone on $[a,c]$ whenever $\int_{\R^d}\beta(\bar\rho(x))dx<+\infty$.
	\end{enumerate}
\end{lemma}
\begin{proof}
1. Let $\rho$ be a weak solution on $[a,c]$, and let $\t\leq\t'$ be two real numbers in $(a,c)$. If $\t=\t'$, the claim follows from \eqref{eqn_label}. Otherwise, we have $\bb\in L^1((\t,\t');BV_{loc}(\R^d;\R^d))$, and $\bb$ satisfies \eqref{eqn_GH} on $[\t,\t']$. By Theorem \ref{thm_ambrosio}(1), there exists at most one weak solution on $[\t,\t']$ with initial datum $\rho_\t$. Both $\rho\lfloor_{[\t,\t']}$ and $\rho^{\eeta^{[a,c]},\t}[\rho_\t]$ are such solutions, the latter by Lemma \ref{lem_ineq}, so that they coincide, and by \eqref{eqn_composition} we have
	\begin{equation*}
	\rho_{\t'}=\rho_\t\circ S_{\t,\t'}.
	\end{equation*}

\vspace{\baselineskip}
2. Let $\bar\rho\in L^\infty(\R^d)$. By Lemma \ref{lem_ineq}, $\rho^\star$ is a weak solution on $[a,c]$ with initial datum $\bar\rho$, and \eqref{eqn_char_interval} is \eqref{eqn_composition} with $\theta=a$. Let $\beta$ be an entropy. Since $S_{a,\t}$ is measure preserving for every $\t\in(a,c)$, we have
\begin{equation*}
\int_{\R^d}\beta(\rho^\star_\t(x))\,dx=\int_{\R^d}\beta\big(\bar\rho(S_{a,\t}(x))\big)\,dx=\int_{\R^d}\beta(\bar\rho(x))\,dx
\end{equation*}
for every $\t\in(a,c)$, and the same holds trivially for $\t=a$. If $c<+\infty$, Lemma \ref{lem_lsc} and weak-star continuity give $\int_{\R^d}\beta(\rho^\star_c)\leq\int_{\R^d}\beta(\bar\rho)$. This proves the lemma.
\end{proof}
\subsection{Conclusion}
We first prove a contraction property, which is the counterpart of Kru\v{z}kov's $L^1$ contraction. Theorem \ref{thm_PDE} will then follow easily.
\begin{proposition}\label{prop_contraction}
Let $\beta$ be a strictly convex entropy, and let $\psi$ be an entropy such that, for some $C\in[0,+\infty)$, we have
\begin{equation}\label{eqn_psi_dominated}
\psi(r_1-r_2)\leq C\big(\beta(r_1)+\beta(r_2)\big)\qquad\text{for all }r_1,r_2\in\R.
\end{equation}
Let $I=[a,c]$ be a closed interval with $a\in\R$ and $c\in(a,+\infty]$, and let $\rho$ and $\rho'$ be $\beta$-monotone solutions on $I$, with possibly different initial data. Then the map
\begin{equation*}
I\ni t\longmapsto\kappa(t):=\int_{\R^d}\psi(\rho_t(x)-\rho'_t(x))\,dx
\end{equation*}
is non-increasing.
\end{proposition}
\begin{proof}
By \eqref{eqn_psi_dominated}, we have $\kappa(t)\leq C\int_{\R^d}\big(\beta(\rho_t)+\beta(\rho'_t)\big)<+\infty$ for every $t\in I$. Let
\begin{equation*}
M:=\max\big\{\|\rho\|_{L^\infty(I\times\R^d)},\|\rho'\|_{L^\infty(I\times\R^d)}\big\},
\end{equation*}
so that, by weak-star continuity, $\|\rho_t\|_{L^\infty(\R^d)}\leq M$ and $\|\rho'_t\|_{L^\infty(\R^d)}\leq M$ for every $t\in I$. Let us first establish three properties of $\kappa$.

\vspace{\baselineskip}
1. Let us prove that $\kappa$ is right-continuous on $I$. Let $u\in I$ with $I\cap(u,+\infty)\neq\emptyset$, and let $\e>0$. By Lemma \ref{lem_right_continuity}(2), applied to $\rho$ and to $\rho'$, there exist $R>0$ and $\delta>0$ such that, for every $v\in[u,u+\delta]\cap I$, we have
\begin{equation*}
\int_{\R^d\backslash B_R}\big(\beta(\rho_v(x))+\beta(\rho'_v(x))\big)dx\leq\e.
\end{equation*}
By \eqref{eqn_psi_dominated}, we deduce that, for every $v\in[u,u+\delta]\cap I$, we have
\begin{equation*}
|\kappa(v)-\kappa(u)|\leq\int_{B_R}\big|\psi(\rho_v(x)-\rho'_v(x))-\psi(\rho_u(x)-\rho'_u(x))\big|\,dx+2C\e.
\end{equation*}
By Lemma \ref{lem_right_continuity}(3), $\rho_v-\rho'_v\to\rho_u-\rho'_u$ in $L^1(B_R)$ as $v\downarrow u$. Since these functions take values in $[-2M,2M]$, on which $\psi$ is uniformly continuous, the first term in the right-hand side tends to $0$ as $v\downarrow u$. Hence $\limsup_{v\downarrow u}|\kappa(v)-\kappa(u)|\leq 2C\e$, and since $\e>0$ is arbitrary, $\kappa(v)\to\kappa(u)$ as $v\downarrow u$.

\vspace{\baselineskip}
2. Let us prove that $\kappa$ is lower semicontinuous on $I$. For every $u\in I$, $\rho_v-\rho'_v$ converges weakly-star in $L^\infty(\R^d)$ to $\rho_u-\rho'_u$ as $v\to u$, whence $\kappa(u)\leq\liminf_{v\to u}\kappa(v)$ by Lemma \ref{lem_lsc}, since $\psi$ is an entropy.

\vspace{\baselineskip}
3. Let us prove that, if $s\in I$ and $t\in(s,+\infty]$ satisfy $[s,t]\subset I$ and $(s,t)\cap D=\emptyset$, then $\kappa$ is constant on $(s,t)$. Let $\t<\t'$ be two real numbers in $(s,t)$, and let $S_{\t,\t'}$ be defined as in the previous subsection with respect to the interval $[s,t]$. Since $\rho\lfloor_{[s,t]}$ and $\rho'\lfloor_{[s,t]}$ are weak solutions on $[s,t]$, Lemma \ref{lem_interval_unique}(1) gives
\begin{equation*}
\rho_{\t'}-\rho'_{\t'}=\big(\rho_\t-\rho'_\t\big)\circ S_{\t,\t'}.
\end{equation*}
Since $S_{\t,\t'}$ is measure preserving, we obtain
\begin{equation*}
\kappa(\t')=\int_{\R^d}\psi\big((\rho_\t-\rho'_\t)(S_{\t,\t'}(x))\big)\,dx=\kappa(\t).
\end{equation*}

\vspace{\baselineskip}
4. Let us conclude. Let $\mathscr{P}$ be the family of closed subintervals $J\subset I$ with non-empty interior such that $\kappa$ is non-increasing on $J$. Let us check that $\mathscr{P}$ satisfies (F1), (F2) and (F3) of Lemma \ref{lem_induction}. Let $s,t\in[-\infty,+\infty]$ with $s<t$ and $[s,t]\subset I$. In particular $s\in I$.

\vspace{\baselineskip}
(F1) If $(s,t)\cap D=\emptyset$, then $\kappa$ is constant on $(s,t)$ by Step 3, this constant is equal to $\kappa(s)$ by Step 1, and, if $t<+\infty$, we have $\kappa(t)\leq\kappa(s)$ by Step 2. Hence $[s,t]\in\mathscr{P}$.

\vspace{\baselineskip}
(F2) If $u\in(s,t)$ is such that $\kappa$ is non-increasing on $[s,u]$ and on $[u,t]$, then for all $v,w\in[s,t]$ with $v\leq u\leq w$, we have $\kappa(v)\geq\kappa(u)\geq\kappa(w)$, so that $\kappa$ is non-increasing on $[s,t]$, and $[s,t]\in\mathscr{P}$.

\vspace{\baselineskip}
(F3) If $\kappa$ is non-increasing on every compact interval $J\subset(s,t)$ with non-empty interior, then $\kappa$ is non-increasing on $(s,t)$, and for every $v\in(s,t)$, we have by Step 1 that
\begin{equation*}
\kappa(s)=\lim_{w\downarrow s}\kappa(w)\geq\kappa(v),
\end{equation*}
and, if $t<+\infty$, we have by Step 2 that
\begin{equation*}
\kappa(t)\leq\liminf_{w\uparrow t}\kappa(w)\leq\kappa(v).
\end{equation*}
Hence $[s,t]\in\mathscr{P}$.

\medskip
By Lemma \ref{lem_induction}, we have $I\in\mathscr{P}$, which proves the proposition.
\end{proof}

\begin{proof}[Proof of Theorem \ref{thm_PDE}]
	Let $\beta$ be a strictly convex entropy, let $s\in\R$, and let $\bar\rho\in L^\infty(\R^d)$ be such that $\int_{\R^d}\beta(\bar\rho(x))dx<+\infty$. Observe that, by \eqref{eqn_def_rho_sigma}, the map $\rho$ described in Theorem \ref{thm_PDE} is $\rho^{\eeta,s}[\bar\rho]$. In particular, it does not depend on $\beta$.

\vspace{\baselineskip}
1. Existence. By Lemma \ref{lem_ineq}, $\rho:=\rho^{\eeta,s}[\bar\rho]$ is a weak solution on $[s,+\infty)$ with initial datum $\bar\rho$, and by Lemma \ref{lem_monotone}, it is $\tilde\beta$-monotone for every entropy $\tilde\beta$ with $\int_{\R^d}\tilde\beta(\bar\rho(x))dx<+\infty$. In particular, it is $\beta$-monotone.

\vspace{\baselineskip}
2. Uniqueness. Let $\rho'$ be a $\beta$-monotone solution on $[s,+\infty)$ with initial datum $\bar\rho$, and let $\psi$ be given by Lemma \ref{lem_comparison}, which satisfies \eqref{eqn_psi_dominated} with $C=1/2$. By Proposition \ref{prop_contraction} with $I=[s,+\infty)$, the map
\begin{equation*}
[s,+\infty)\ni t\longmapsto\int_{\R^d}\psi(\rho_t(x)-\rho'_t(x))\,dx
\end{equation*}
is non-increasing, and it vanishes at $t=s$ since $\rho_s=\rho'_s=\bar\rho$ and $\psi(0)=0$. Since $\psi\geq0$, it vanishes identically, and since $\psi(r)>0$ for every $r\in\R\backslash\{0\}$, we get $\rho'_t=\rho_t$ for every $t\in[s,+\infty)$.
\end{proof}

\subsection{Further properties of the selected solution}
By \eqref{eqn_propagation}, the solutions given by Theorem \ref{thm_PDE} for different initial times are consistent: if $\rho$ is the solution with initial datum $\bar\rho$ at time $s$, and if $t\geq s$, then the restriction of $\rho$ to $[t,+\infty)$ is the solution with initial datum $\rho_t$ at time $t$. The next corollary shows that the entropies of these solutions are only dissipated at singular times.
\begin{corollary}\label{cor_pure_jump}
Let $s\in\R$ and $\bar\rho\in L^\infty(\R^d)$, let $\rho:=\rho^{\eeta,s}[\bar\rho]$, and let $\tilde\beta$ be an entropy with $\int_{\R^d}\tilde\beta(\bar\rho(x))dx<+\infty$. Then the map
\begin{equation*}
E:[s,+\infty)\ni t\longmapsto\int_{\R^d}\tilde\beta(\rho_t(x))\,dx
\end{equation*}
is non-increasing and right-continuous, and it is constant on every interval $[a,c)\subset[s,+\infty)$ with $(a,c)\cap D=\emptyset$. In particular, its distributional derivative on $(s,+\infty)$ is the non-positive measure
\begin{equation*}
\sum_{t\in D\cap(s,+\infty)}\big(E(t)-E(t^-)\big)\ddelta_t,\qquad\text{where }E(t^-):=\lim_{v\uparrow t}E(v),
\end{equation*}
so that the entropy of $\rho$ only decreases through jumps, at singular times.
\end{corollary}
\begin{proof}
The map $E$ is non-increasing by Lemma \ref{lem_monotone}, and lower semicontinuous by Lemma \ref{lem_lsc}, since $\rho$ is weak-star continuous. Hence it is right-continuous. Let $[a,c)\subset[s,+\infty)$ with $(a,c)\cap D=\emptyset$. For all $\t,\t'\in(a,c)$ with $\t\leq\t'$, we have $\rho_{\t'}=\rho_\t\circ S_{\t,\t'}$ by Lemma \ref{lem_interval_unique}(1), where $S_{\t,\t'}$ is measure preserving. Hence $E(\t')=E(\t)$. By right-continuity, $E$ is constant on $[a,c)$. Finally, $(s,+\infty)\backslash D$ is the union of countably many pairwise disjoint open intervals $(a,c)$ with $(a,c)\cap D=\emptyset$, on each of which $E$ is constant. Hence the distributional derivative of $E$, which is a finite non-positive measure on $(s,+\infty)$ since $E$ is non-increasing and $0\leq E\leq E(s)<+\infty$, is concentrated on the countable set $D\cap(s,+\infty)$, and by right-continuity, its mass at every $t\in D\cap(s,+\infty)$ is $E(t)-E(t^-)$.
\end{proof}

Monotonicity for a strictly convex entropy is used in the proof of uniqueness only through Lemma \ref{lem_right_continuity}: it forbids the solution from recovering, right after a singular time, the oscillations which it lost at that time. This is precisely what the density $\rho^B$ of Section \ref{sec_example} does after time $0$. The following proposition shows that strict convexity cannot be dispensed with.
\begin{proposition}\label{prop_abs_value}
Let $\bb$ be the vector field of Section \ref{sec_example}, and let $\beta(r):=|r|$ for $r\in\R$. There exists $\bar\rho\in L^\infty(\R^2)$ with compact support and values in $\{0,1\}$, for which there exist two distinct $\beta$-monotone solutions on $[-1,+\infty)$ with initial datum $\bar\rho$.
\end{proposition}
\begin{proof}
Let $\eeta^M$ be the Lagrangian representation of $(1,\bb)$ satisfying the Markov property, given by Theorem \ref{thm_main} with $D=\{0\}$, and let $\eeta':=\eeta^W+\eeta^B$ be the Lagrangian representation of $(1,\bb)$ constructed in the proof of Theorem \ref{thm_two_non_markov}. By Theorem \ref{thm_unique_lagrang_rep}, the restrictions of $\eeta^M$ and $\eeta'$ to $(-\infty,0]$ and to $[0,+\infty)$ coincide. Since $M_0$ only depends on these restrictions, and since $\eeta^M$ satisfies the Markov property, we get $\eeta^M=M_0(\eeta^M)=M_0(\eeta')$. Let $K\subset\R^2$ be a compact set containing all points at distance at most $\|\bb\|_{L^\infty}$ from $[0,1]^2$, and let $\bar\rho:=\chi_{\mathscr{W}\cap K}$. The maps $\rho^1:=\rho^{\eeta^M,-1}[\bar\rho]$ and $\rho^2:=\rho^{\eeta',-1}[\bar\rho]$ are non-negative weak solutions on $[-1,+\infty)$ with initial datum $\bar\rho$ by Lemma \ref{lem_ineq}, and by \eqref{eqn_def_rho_sigma} and monotone convergence, they satisfy $\int_{\R^2}\rho^1_t\,dx=\int_{\R^2}\rho^2_t\,dx=\Leb{2}(\mathscr{W}\cap K)$ for every $t\in[-1,+\infty)$. In particular, both are $\beta$-monotone. Let $A$ be the set defined in the proof of Theorem \ref{thm_two_non_markov}. Since $|\g(-1)-\g(0)|\leq\|\bb\|_{L^\infty}$ for $\eeta^M$-a.e.\ $\g\in\G$, we have $A\subset\{\g\in\G\,:\,\g(-1)\in\mathscr{W}\cap K,\ \g(1)\in\mathscr{B}\}$ up to an $\eeta^M$-negligible set, whence, by \eqref{eqn_def_rho_sigma} and monotone convergence again,
\begin{equation*}
\begin{split}
\int_{\mathscr{B}}\rho^1_1(x)\,dx&=\eeta^M(\{\g\in\G\,:\,\g(-1)\in\mathscr{W}\cap K,\ \g(1)\in\mathscr{B}\})\\
&\geq\eeta^M(A)=M_0(\eeta')(A)\geq\frac14,
\end{split}
\end{equation*}
whereas, as in the proof of Theorem \ref{thm_two_non_markov}, we have
\begin{equation*}
\int_{\mathscr{B}}\rho^2_1(x)\,dx\leq\eeta'(\{\g\in\G\,:\,\g(-1)\in\mathscr{W},\ \g(1)\in\mathscr{B}\})=0.
\end{equation*}
Hence $\rho^1\neq\rho^2$.
\end{proof}
By Theorem \ref{thm_PDE} with $s=-1$, the solution $\rho^1$ in the above proof is the unique $\tilde\beta$-monotone solution with initial datum $\bar\rho$, for every strictly convex entropy $\tilde\beta$. Hence $\rho^2$ is $\tilde\beta$-monotone for no strictly convex entropy $\tilde\beta$.

\subsection*{Acknowledgements} This work was completed at the Gran Sasso Science Institute, which I thank for providing excellent working conditions. I thank Luis Silvestre for an encouraging discussion on the results of this paper during the Journ\'ees EDP 2026 in Aussois, and I thank Stefano Bianchini for discussions related to this work. 
\subsection*{Use of AI}
A first draft of this paper, written without AI assistance, contained Theorems \ref{thm_main} and \ref{thm_PDE} for a discrete set $D$, with the square of the $L^2$ norm as the only entropy in Theorem \ref{thm_PDE}, as well as Theorem \ref{thm_two_non_markov}. I then used Claude Opus 5.5 (Anthropic). It suggested the induction argument of Lemma \ref{lem_induction}, which extends the results to closed countable sets $D$. I had not foreseen this argument and found it elegant. It then helped design the proof of Theorem \ref{thm_PDE} for an arbitrary strictly convex entropy. It also assisted with the exposition, the literature review, the bibliography, and the TikZ code of the figures. I have checked all arguments and take full responsibility for the content of this paper.

\subsection*{Conflict of interest}
The author declares that he has no conflict of interest.

\subsection*{Data availability}
Data sharing is not applicable to this article, as no datasets were generated or analysed during the current study.

\end{document}